\documentclass[12pt, reqno]{amsart}
\usepackage{lmodern}
\usepackage[margin=1in]{geometry}

\usepackage{amssymb, mathtools}
\usepackage{graphicx,float}
\usepackage{subcaption}
\usepackage[Tol]{colorblind}

\usepackage{thmtools,thm-restate}
\makeatletter
\@ifundefined{newcounteralias}{}{%
  \renewcommand\thmt@autorefsetup{%
    \@xa\def\csname\thmt@envname autorefname\@xa\endcsname
    \@xa{\thmt@thmname}%
  }%
}
\makeatother

\usepackage{hyperref} 
\usepackage[capitalise, noabbrev]{cleveref}

\hypersetup{colorlinks, linkcolor=T-D-S11, citecolor=T-D-S11, urlcolor=T-D-S11}

\DeclareMathOperator{\lk}{lk}
\DeclareMathOperator{\st}{st}
\DeclareMathOperator{\del}{del}
\newcommand{\cF}{\mathcal{F}}

\newcommand{\cI}{\mathcal{I}}
\newcommand{\cB}{\mathcal{B}}
\newcommand{\cS}{\mathcal{S}}

\newcommand{\bbk}{\Bbbk}
\newcommand{\Bf}{B_{\text{front}}}
\newcommand{\Bb}{B_{\text{back}}}
\newcommand{\Bc}{B_{\text{center}}}
\DeclareMathOperator{\Span}{span}
\DeclareMathOperator{\Shell}{Shell}
\newcommand{\Srev}[1]{\Shell_{\text{rev}}{#1}}
\newcommand{\comp}[1]{\langle #1 \rangle}

\renewcommand{\emptyset}{\varnothing}

\newtheorem{theorem}{Theorem}[section]

\newtheorem{proposition}[theorem]{Proposition}
\newtheorem{corollary}[theorem]{Corollary}
\newtheorem{lemma}[theorem]{Lemma}

\theoremstyle{definition}
\newtheorem{definition}[theorem]{Definition}
\newtheorem{example}[theorem]{Example}
\newtheorem{remark}[theorem]{Remark}
\newtheorem{question}[theorem]{Question}

\newtheorem{claim}{Claim}[theorem]

\newcommand{\claimsfor}[1]{%
  \setcounter{claim}{0}%
  \renewcommand{\theclaim}{#1.\arabic{claim}}%
  \def\theHclaim{main.#1.\arabic{claim}}
}

\crefname{mainthm}{Theorem}{Theorems}
\crefname{claim}{Claim}{Claims}

\usepackage{tikz}
\usepackage{tikz-cd}
\usetikzlibrary{backgrounds}
\usetikzlibrary{decorations.markings}
\tikzset{degil/.style={
            decoration={markings,
            mark= at position 0.5 with {
                  \node[transform shape] (tempnode) {$\backslash$};
                  }
              },
              postaction={decorate}
}
}
\usepackage[font=small]{caption}

\title[Special cases of the partitionability conjecture]{The partitionability conjecture for balls and two-dimensional Cohen--Macaulay complexes}
\author{Yirong Yang}
\address[Y. Yang]{School of Mathematics, Georgia Institute of Technology, Atlanta, GA, USA}
\email{yyang917@gatech.edu}
\date{December 28, 2026}

\begin{document}

\begin{abstract}
   The longstanding Partitionability Conjecture states that all Cohen--Macaulay simplicial complexes are partitionable. It was disproved by Duval, Goeckner, Klivans, and Martin in 2016. Their counterexamples have dimension at least $3$ and are not triangulations of manifolds, leaving the conjecture open when restricted to the class of simplicial balls and that of $2$-dimensional simplicial complexes. We resolve these two cases. First, we construct an infinite family of nonpartitionable simplicial $d$-balls for every $d \ge 3$. We also present nonpartitionable balls with vertex numbers as small as $12$. Moreover, we prove that all $2$-dimensional Cohen--Macaulay simplicial complexes are partitionable. 
\end{abstract}

\maketitle

\section{Introduction}
\subsection{Motivation and results}
Cohen--Macaulay simplicial complexes are central objects to study in combinatorial topology and combinatorial commutative algebra. These complexes connect the two areas through Stanley--Reisner theory, introduced in Stanley's celebrated proof of the Upper Bound Conjecture for spheres \cite{MR458437}. Specifically, for any simplicial complex $\Delta$ and any field $\bbk$, we can define the Stanley--Reisner ring $\bbk[\Delta]$ of $\Delta$ over $\bbk$. We say that $\Delta$ is \emph{Cohen--Macaulay} if $\bbk[\Delta]$ is Cohen--Macaulay for any $\bbk$. Although the definition is algebraic, Reisner \cite{MR407036} gave a purely topological characterization of Cohen--Macaulay complexes. In particular, all simplicial balls and spheres are Cohen--Macaulay. 

A pure simplicial complex $\Delta$ is \emph{partitionable} if it can be decomposed into pairwise disjoint Boolean intervals whose top elements are the facets of $\Delta$. Partitionability was introduced by Ball and Provan \cite{ballthesis, provanthesis, MR655557}. The property and its variants have been extensively studied; see \cite{MR1384886, part08, part11, part21, part22, part26}. Recently, Woodroofe \cite{woodroofe2026} showed that the problem of deciding the partitionability of a complex is NP-complete. Partitionability plays a central role in the attempt to understand Cohen--Macaulay complexes combinatorially. The longstanding \emph{Partitionability Conjecture}, proposed by Stanley \cite{MR526314} and independently by Garsia \cite{MR597728} for order complexes, posits that Cohen--Macaulay complexes are partitionable. Had the conjecture been true, it would have provided a combinatorial interpretation of the $h$-numbers of Cohen--Macaulay complexes, which are always nonnegative. However, it was disproved by Duval, Goeckner, Klivans, and Martin \cite{MR3519473} in 2016. Their counterexamples are even \emph{constructible}, which is a stronger property than being Cohen--Macaulay (see \cite{MR364231}). 

Although the Partitionability Conjecture is false in full generality, it remains interesting to investigate whether it holds for certain classes of Cohen--Macaulay complexes. In 2019, Juhnke and Venturello \cite{MR4049841} provided a balanced counterexample. Since none of the existing counterexamples triangulates a manifold, it is natural to ask:
\begin{question}\cite[Question 4.1]{MR3519473}
    Is every simplicial ball partitionable?
\end{question}
In this paper, we answer this question in the negative:
\begin{restatable}{mainthm}{thmA}\label{thm:infinitefam}
For all $d \ge 3$, there exists an infinite family of $d$-dimensional simplicial balls that are constructible but not partitionable.
\end{restatable}
This is in contrast to the case of convexly realizable balls, which are all partitionable \cite[Proposition III.2.8]{MR1453579}. In addition, we present constructible but nonpartitionable balls with as few as $12$ vertices, making them the smallest known nonpartitionable Cohen--Macaulay complexes. This addresses the comment by the authors of \cite{MR3519473} that they ``do not know if there exists a smaller counterexample" (than the $16$-vertex complex $C_3$). Moreover, our nonpartitionable $3$-balls are non-evasive and hence collapsible (see \cref{rem:collapseevasive}). Both notions are combinatorial strengthenings of contractibility.

Lastly, previous counterexamples to the Partitionability Conjecture are all of dimension three and higher, leaving the conjecture open in dimension two. This problem is discussed in \cite[Section 6]{woodroofe2026}. Santamar\'ia-Galvis \cite{MR4451421} proved the partitionability of all triangulations of the real projective plane (which is Cohen--Macaulay over any field of characteristic not equal to $2$) and the dunce hat, providing positive evidence to the conjecture. In this paper, we show that the Partitionability Conjecture is indeed true in dimension two. 

\begin{restatable}{mainthm}{thmB}\label{thm:2dpartitionability}
    Let $\Delta$ be a $2$-dimensional Cohen--Macaulay simplicial complex. Then $\Delta$ is partitionable.
\end{restatable}




\subsection{Overview} 
The paper is organized as follows. In \cref{sec:prelim}, we recall necessary definitions and introduce notation. In \cref{sec:nonpartballs}, we present three explicit examples of nonpartitionable but constructible balls, and generalize one example to an infinite family. This proves \cref{thm:infinitefam} for $d = 3$. In \cref{sec:operations}, we analyze how taking links, stars, and performing stellar moves interact with partitionability. In particular, we conclude \cref{thm:infinitefam} for all $d \ge 3$ and show that stellar welds do not preserve partitionability. In \cref{sec:final}, we show that the spheres obtained by coning over the boundaries of our nonpartitionable balls are all shellable, leaving open the problem of the existence of a nonpartitionable sphere. \cref{sec:2dpartition} is dedicated to proving \cref{thm:2dpartitionability}. 

This paper contains results obtained with a nontrivial amount of AI assistance. See \cref{sec:ai} for a detailed description of the AI usage.

\section{Preliminaries}\label{sec:prelim}
This paper assumes familiarity with simplicial complexes. We refer the reader to \cite{MR1453579} and \cite[Part II]{MR1373690} for background. All complexes mentioned in the paper are assumed to be finite and pure unless otherwise stated. Whenever we mention a ball (resp., sphere) we mean a simplicial ball (resp., sphere), which is a simplicial complex whose geometric realization is homeormorphic to a topological ball (resp., sphere). 

A \emph{relative simplicial complex} $\Phi$ on a vertex set $V$ is a \emph{convex} collection of subsets of $V$, i.e., if $\rho, \tau \in \Phi$ and $\rho \subseteq \sigma \subseteq \tau$, then $\sigma \in \Phi$. When we mention a complex without the adjective ``relative," we mean a standard (sometimes called an ``absolute") simplicial complex. Any relative complex can be expressed as a pair $(\Delta, \Gamma)\coloneq \Delta \setminus \Gamma$, where $\Delta$ is a simplicial complex and $\Gamma$ is a subcomplex of $\Delta$. 

Let $\Delta$ be a $d$-dimensional simplicial complex and $\cF(\Delta)$ its set of facets. We say that:
\begin{itemize}
\item $\Delta$ is \emph{partitionable} if there exists a \emph{partitioning} $\bigsqcup_{F \in \cF(\Delta)}[R(F), F]$ of $\Delta$, where $[R(F), F]$ denotes the Boolean interval $\{\sigma \in \Delta: R(F) \subseteq \sigma \subseteq F\}$. Let $I_F\coloneq [R(F), F]$. If $\sigma \in I_F$, then we say that $\sigma$ is \emph{matched} to $F$. In this case, if $\Gamma \subseteq \Delta$ is a $d$-dimensional subcomplex containing $F$, then we also say that $\sigma$ is matched to $\Gamma$.

\item $\Delta$ is \emph{shellable} if there exists an ordering $F_1, \dots, F_n$ of its facets such that for every $i \in [n]$, the set of faces $\{\sigma \subseteq F_i: \sigma \nsubseteq F_j \text{ for all } j < i\}$ ordered by inclusion has a unique minimal element $R(F_i)$. This induces a partitioning $\Delta = \bigsqcup_{i = 1}^n[R(F_i), F_i]$. Several equivalent definitions of shellability can be found in \cite[Chapter 8]{MR1311028}. 

\item $\Delta$ is \emph{constructible} if either $\Delta$ is a simplex, or $\Delta = \Delta_1 \cup \Delta_2$, where $\Delta_1$, $\Delta_2$ are two $d$-dimensional constructible complexes such that $\Delta_1 \cap \Delta_2$ is a $(d-1)$-dimensional constructible complex.
\end{itemize}
The following (non)implications hold.
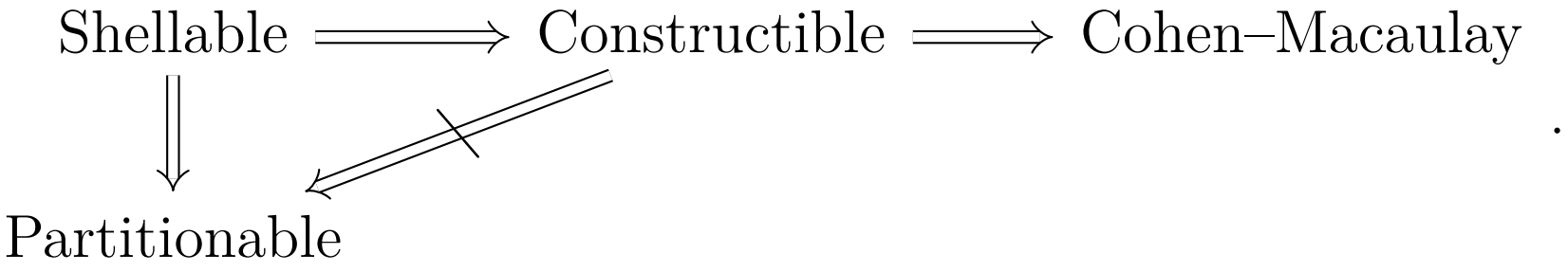
\[
\begin{tikzcd}[arrows=Rightarrow]
   \text{Shellable} \arrow{r}\arrow{d} & \text{Constructible} \arrow{r}\arrow[degil]{dl} & \text{Cohen--Macaulay} \\
   \text{Partitionable} & &
\end{tikzcd}.
\]
The definitions of partitionability and shellability can be naturally extended to relative complexes. 

A subcomplex $\Gamma \subseteq \Delta$ with vertex set $W$ is \emph{induced} if $\sigma \in \Gamma$ for every $\sigma \in \Delta$ such that $\sigma \subseteq W$. Our constructions rely on the fact that $\Delta_1 \cup \Delta_2$ is a well-defined simplicial complex when $\Delta_1 \cap \Delta_2$ is induced in $\Delta_1$.

\section{Nonpartitionable balls}\label{sec:nonpartballs}
Our construction of nonpartitionable balls begins with the nonpartitionable relative complex $Q = (\bar{Q}, A)$ from \cite{MR3519473}. The complex $\bar{Q}$ is a shellable $3$-ball on the vertex set $\{0, \dots, 9\}$ with facets
\begin{equation}\label{eq:Qfacets}
    \begin{array}{*{7}{l}}
        1\ {\bf 2\ 4\ 9}, & 1\ {\bf 2\ 6\ 9}, & 1\ {\bf 5\ 6\ 9}, & 1\ {\bf 5\ 8\ 9}, & 1\ {\bf 4\ 8\ 9}, & 1\ 4\ 5\ 8, & {\bf 1}\ 4\ {\bf 5\ 7}, \\
        \underline{4}\ {\bf 5\ \underline{7\ 8}}, & 1\ 2\ 5\ 6, & {\bf 0\ 1}\ 2\ {\bf 5}, & \underline{{\bf 0}\ 2}\ {\bf 5\ \underline{6}}, & {\bf \underline{0}\ 1}\ \underline{2\ {\bf 3}}, & 1\ \underline{2\ 3\ 4}, & {\bf 1}\ \underline{{\bf 3}\ 4\ {\bf 7}}.
    \end{array}
\end{equation}
Its subcomplex $A$ is a shellable $2$-ball on the boundary of $\bar{Q}$ with facets
\begin{equation*}
0\ 2\ 6, \quad 0\ 2\ 3, \quad 2\ 3\ 4, \quad 3\ 4\ 7, \quad 4\ 7\ 8.
\end{equation*}

\begin{figure}[h]
    \centering
    \scalebox{1}{
\begin{tikzpicture}[line cap=round,
    line join=round,
    v/.style={circle,fill=black, inner sep=2pt},
    blk/.style={black, very thick}
    ]

\begin{scope}[shift={(0,0)}]
\newdimen\R
\R=50pt
\newdimen\r
\r=28pt


\foreach \x/\l/\p/\c in
    {90/{$9$}/above/v9,
     150/{$6$}/left/v6,
     210/{$0$}/left/v0,
     270/{$1$}/below/v1,
     330/{$7$}/right/v7,
     30/{$8$}/right/v8%
    }
     \node[v, label={\p:\l}] (\c) at (\x:\R) {};

\foreach \x/\l/\p/\c in
    {30/{$4$}/above/v4,
     150/{$2$}/above/v2,
     270/{$3$}/above/v3%
    }
     \node[v, label={\p:\l}] (\c) at (\x:\r) {};

\draw[blk] (90:\R) \foreach \x in {150,210,270,330,30,90} {  -- (\x:\R) };

\draw[blk] (v4) -- (v3) -- (v2) -- (v4);

\draw[blk] (v4) -- (v8);
\draw[blk] (v4) -- (v9);
\draw[blk] (v4) -- (v7);

\draw[blk] (v3) -- (v7);
\draw[blk] (v3) -- (v1);
\draw[blk] (v3) -- (v0);

\draw[blk] (v2) -- (v0);
\draw[blk] (v2) -- (v6);
\draw[blk] (v2) -- (v9);

\begin{scope}[on background layer]
    \path[fill=T-Q-B0, draw=none]
        (v6.center) -- (v2.center) -- (v4.center)
        -- (v8.center) -- (v7.center) -- (v3.center)
        -- (v0.center) -- cycle;
\end{scope}
\end{scope}

\begin{scope}[shift={(5,0)}]
\newdimen\R
\R=50pt

\foreach \x/\l/\p/\c in
    {90/{$9$}/above/v9r,
     150/{$8$}/left/v8r,
     210/{$7$}/left/v7r,
     270/{$1$}/below/v1r,
     330/{$0$}/right/v0r,
     30/{$6$}/right/v6r%
    }
     \node[v, label={\p:\l}] (\c) at (\x:\R) {};

     \draw[blk] (90:\R) \foreach \x in {150,210,270,330,30,90} {  -- (\x:\R) };

\node[v, label={[label distance=2pt]right: $5$}] (v5r) at (0,0) {};

\foreach \x in {v9r,v8r,v7r,v1r,v0r,v6r}\draw[blk](v5r)--(\x);
\end{scope}

\end{tikzpicture}
}
    \caption{The boundary of $\bar{Q}$ with views from front and back. Triangles belonging to $A$ are shaded.}
    \label{fig:q}
    \end{figure}
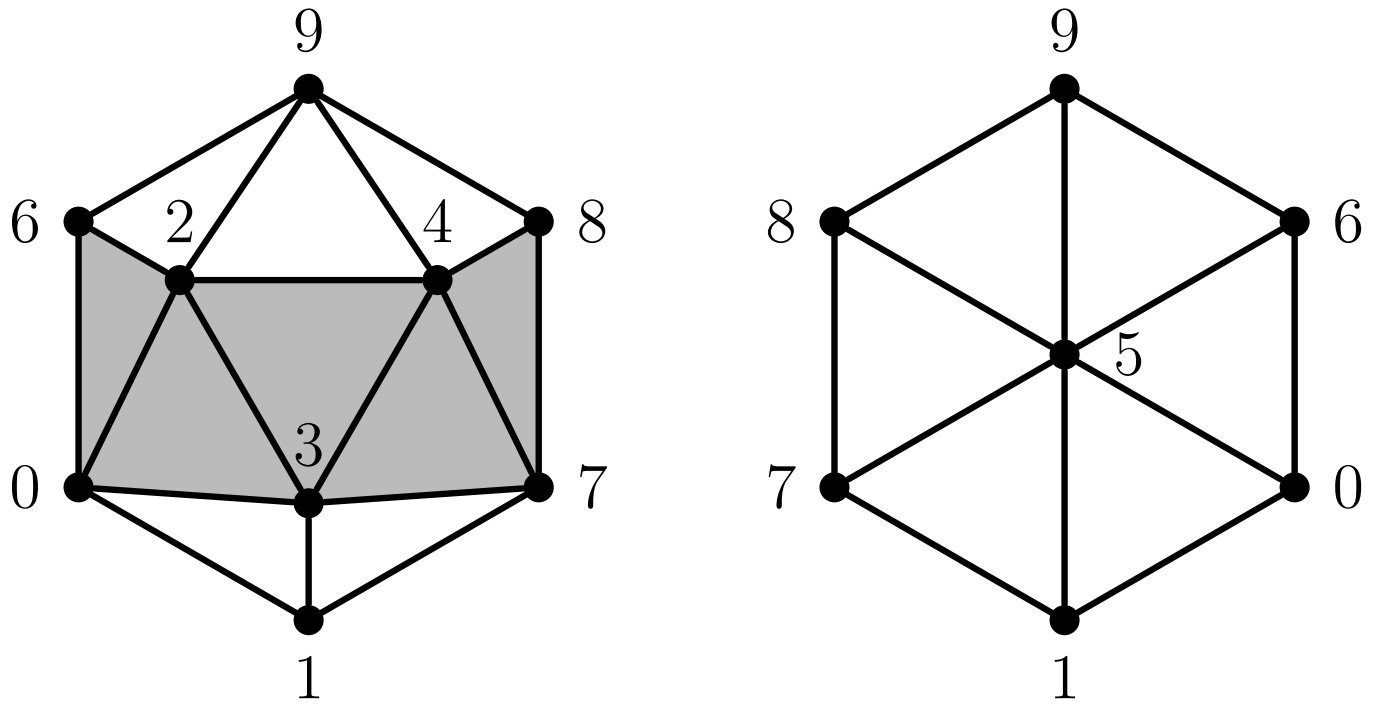
    
In (\ref{eq:Qfacets}), the triangles of the boundary $\partial Q$ of $Q$ are highlighted in boldface, and those of $A$ are underlined. See \cref{fig:q} for an illustration of $\partial \bar{Q}$. The $f$-vectors of these complexes are
\[
f(\bar{Q}) = (1, 10, 31, 36, 14), \quad f(A) = (1,7,11,5,0), \quad f(Q) = (0, 3, 20, 31, 14). 
\]
Moreover, $\bar{Q}$ has the automorphism $\tau\coloneq (0\ 7)(2\ 4)(6\ 8)$. This symmetry and the proof of the nonpartitionability of $Q$ in \cite{MR3519473} is the key to our construction. We include the latter here for completeness.

\begin{lemma}\label{lem:Qnonpart}\cite[Theorem 3.3]{MR3519473}
    The relative complex $Q$ is not partitionable.
\end{lemma}
\begin{proof}
    Suppose for contradiction that $Q$ admits a partitioning $Q = \bigsqcup_{F \in \cF(Q)}I_F$. The key observation is that, since $4\ 8 \notin Q$, no $I_F$ can contain two triangles with the edge $4\ 8$. Since $4\ 8\ 9$ is a boundary triangle, $4\ 8\ 9 \in I_{1\ 4\ 8\ 9}$. This means $1\ 4\ 8 \notin I_{1\ 4\ 8\ 9}$, which forces $1\ 4\ 8 \notin I_{1\ 4\ 5\ 8}$. This in turn forces $4\ 5\ 8 \notin I_{1\ 4\ 5\ 8}$. Therefore, $4\ 5 \notin I_{1\ 4\ 5\ 8}$. The only two other facets containing $4\ 5$ are $1\ 4\ 5\ 7$ and $4\ 5\ 7\ 8$. Meanwhile, these are also the only two facets containing $5\ 7$. For a facet $F$ between these two options, if $4\ 5 \in I_F$ then $4\ 5\ 7 \in I_F$. Similarly, if $5\ 7 \in I_F$ then $4\ 5\ 7 \in I_F$. Therefore, $4\ 5$ and $5\ 7$ must be matched to the same facet, forcing $5$ to be matched to that facet as well. To summarize, 
    \[
    5 \in I_{1\ 4\ 5\ 7} \quad \text{or} \quad 5 \in I_{4\ 5\ 7\ 8}.
    \]
    Now, apply the automorphism $\tau$ to the above argument. In particular, it would start with the fact that $2\ 6 \notin Q$. This eventually leads to
    \[
    5 \in I_{0\ 1\ 2\ 5} \quad \text{or} \quad 5 \in I_{0\ 2\ 5\ 6}.
    \]
    Therefore, $5$ is matched to two different facets, which is a contradiction. 
\end{proof}
Notice that although $Q$ is missing all faces of $A$, the proof of \cref{lem:Qnonpart} only uses the fact that $2\ 6, \ 4\ 8 \notin Q$ (the same observation is used in the proof of \cite[Theorem 3.5]{MR3519473}). Therefore, we conclude that 

\begin{lemma}\label{lem:Qnonpart2648}
    Let $A'$ be a collection of faces of $\bar{Q}$ such that $\{2\ 6,\, 4\ 8\} \subseteq A' \subseteq A$, then the face lattice of $\bar{Q}$ restricted to the sets in $\bar{Q} \setminus A'$ cannot be partitioned into Boolean intervals such that the top element of each interval is a facet of $\bar{Q}$. 
\end{lemma}

In spirit, the statement means that ``$\bar{Q} \setminus A'$ is not partitionable" under the hypothesis, but since $\bar{Q} \setminus A'$ is not necessarily a valid relative complex (for example, it can contain $2$ but not $2\ 6$), we avoid using the terminology here.

\subsection{A first example}

In \cite[Theorem 3.5]{MR3519473}, a nonpartitionable complex $C_3$ is built by gluing together three copies of $\bar{Q}$ along $A$. The gluing preserves the obstruction to partitionability of the relative complex $Q$. However, since every triangle of $A$ is contained in three facets of $C_3$, the complex $C_3$ does not triangulate a manifold. We now push this strategy further and use it to produce nonpartitionable balls.

We begin by constructing a $25$-vertex nonpartitionable $3$-ball $B_{25, 84}$ using $Q$. This will serve as the base case of our infinite family. 

\begin{example}[$B_{25, 84}$]\label{ex:25vert}
    We describe a way to glue six copies of $\bar{Q}$ together. For $i \in \{0, \dots, 5\}$, define $\phi_i$ on the vertex set $\{0, \dots, 9\}$ of $\bar{Q}$ by
    \begin{equation}\label{eq:vertmap}
    \begin{aligned}
        \phi_0(0, \dots, 9) &= (0, \dots, 9),\\
        \phi_1(0, \dots, 9) &= (0, {\bf 10}, 2, 3, 4, {\bf 11}, 6, 7, 8, {\bf 12}),\\
        \phi_2(0, \dots, 9) &= (9, {\bf 13}, 8, 5, 7, {\bf 14}, 4, 1, 3, {\bf 15}),\\
        \phi_3(0, \dots, 9) &= (9, {\bf 16}, 6, 5, 0, {\bf 17}, 2, 1, 3, {\bf 18}),\\
        \phi_4(0, \dots, 9) &= (12, {\bf 19}, 8, 11, 7, {\bf 20}, 4, 10, 3, {\bf 21})\\
        &= (\phi_1(9), {\bf 19}, \phi_1(8), \phi_1(5), \phi_1(7), {\bf 20}, \phi_1(4), \phi_1(1), \phi_1(3), {\bf 21})\\
        \phi_5(0, \dots, 9) &= (12, {\bf 22}, 6, 11, 0, {\bf 23}, 2, 10, 3, {\bf 24})\\
        &= (\phi_1(9), {\bf 22}, \phi_1(6), \phi_1(5), \phi_1(0), {\bf 23}, \phi_1(2), \phi_1(1), \phi_1(3), {\bf 24}).
    \end{aligned}
    \end{equation}
    For $i \in \{0, \dots, 5\}$, let
    \[
    \bar{Q}_i \coloneq \phi_i(\bar{Q}), \quad A_i \coloneq \phi_i(A), \quad Q_i \coloneq \phi_i(Q), \quad \text{and} \quad v_i \coloneq \phi_i(v) \text{ for } v \in \{0, \dots, 9\}.
    \]
    For each $i \in [5]$, we have introduced three new vertices $1_i, 5_i, 9_i$ that are not in the previous copies. These vertices correspond to the only three vertices $1, 5, 9$ that are not vertices of $A$, and are highlighted in boldface in (\ref{eq:vertmap}). 

    \begin{figure}[h]
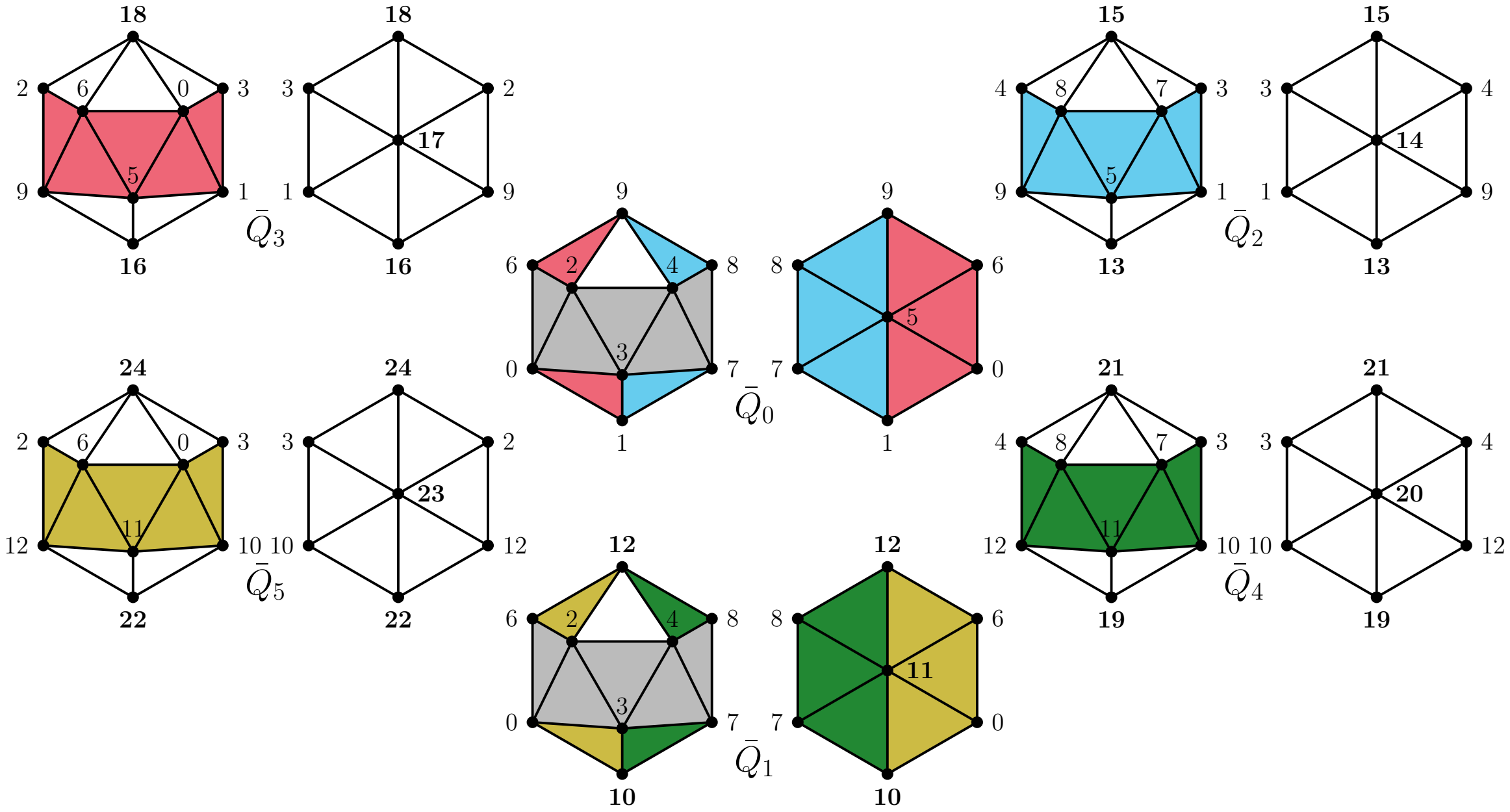

    \centering
    \scalebox{0.6}{
\begin{tikzpicture}[line cap=round,
    line join=round,
    v/.style={circle,fill=black, inner sep=2pt},
    blk/.style={black, very thick}
    ]

\begin{scope}[shift={(0,0)}]
\input{figures/Q0}
\node[font=\Large] at (2.25, -1.5){$\bar{Q}_0$};
\end{scope}

\begin{scope}[shift={(0,-6)}]
\input{figures/Q1}
\node[font=\Large] at (2.25, -1.5){$\bar{Q}_1$};
\end{scope}

\begin{scope}[shift={(8.3,3)}]
\input{figures/Q2}
\node[font=\Large] at (2.25, -1.5){$\bar{Q}_2$};
\end{scope}

\begin{scope}[shift={(-8.3,3)}]
\input{figures/Q3}
\node[font=\Large] at (2.25, -1.5){$\bar{Q}_3$};
\end{scope}

\begin{scope}[shift={(8.3,-3)}]
\input{figures/Q4}
\node[font=\Large] at (2.25, -1.5){$\bar{Q}_4$};
\end{scope}

\begin{scope}[shift={(-8.3,-3)}]
\input{figures/Q5}
\node[font=\Large] at (2.25, -1.5){$\bar{Q}_5$};
\end{scope}
\end{tikzpicture}
}
    \caption{$B_{25, 84}$ is obtained by gluing six copies of $\bar{Q}$ together according to the labeling. Boundary disks identified under the gluing are shown in the same color.}
    \label{fig:b2584}
    \end{figure}
    
    Let $B_{25, 84} \coloneq \bigcup_{i \in \{0, \dots, 5\}} \bar{Q}_i$. \cref{fig:b2584} illustrates how the six copies are glued together. In particular, for $i \in [5]$, 
    \[
    \bar{Q}_i \cap (\bar{Q}_0 \cup \cdots \cup \bar{Q}_{i-1}) = A_i. 
    \]
    Since $A_i$ is an induced subcomplex of $\bar{Q}_i$ for each $i$, the union $B_{25, 84}$ is indeed a simplicial complex. Moreover, $B_{25, 84}$ is a constructible ball since $\bar{Q}_i$ and $A_i$ are shellable for each $i$, and every triangle of $B_{25, 84}$ is contained in at most two facets. Check that 
    \[
    f(B_{25, 84}) = f(\bar{Q}) + 5f(Q) = (1, 25, 131, 191, 84).
    \]
    
    To visualize the symmetries of $B_{25, 84}$, it is helpful to think of $\bar{Q}_0$ and $\bar{Q}_1$ as two central copies identified along $A_0 = A_1$, with $\bar{Q}_0$ in the ``back" ($A_0$ facing us) and $\bar{Q}_1$ in the ``front" ($A_1$ facing away). Additionally, $\bar{Q}_2$ and $\bar{Q}_3$ are respectively glued to the ``right back" and ``left back" of $\bar{Q}_0$, and $\bar{Q}_4$ and $\bar{Q}_5$ are respectively glued to the ``right front" and ``left front" of $\bar{Q}_1$. Thus the ball has a left-right symmetry given by the automorphism 
    \[
    \phi_5\phi_4^{-1}\phi_3\phi_2^{-1}\tau = (0\ 7)(2\ 4)(6\ 8)(13\ 16)(14\ 17)(15\ 18)(19\ 22)(20\ 23)(21\ 24), 
    \]
    inducing $(\bar{Q}_2\ \bar{Q}_3)(\bar{Q}_4\ \bar{Q}_5)$. It also has a front-back symmetry given by the automorphism
    \[
    \phi_5\phi_3^{-1}\phi_4\phi_2^{-1}\phi_1\phi_0^{-1}=(1\ 10)(5\ 11)(9\ 12)(13\ 19)(14\ 20)(15\ 21)(16\ 22)(17\ 23)(18\ 24),
    \]
    inducing $(\bar{Q}_0\ \bar{Q}_1)(\bar{Q}_2\ \bar{Q}_4)(\bar{Q}_3\ \bar{Q}_5)$.

    Lastly, $B_{25, 84}$ is \emph{strongly nonshellable}, meaning that no facet intersects the boundary of $B_{25, 84}$ at a $2$-dimensional ball. Indeed, by construction, all vertices of $B_{25, 84}$ are on its boundary, but every facet intersects the boundary at no more than one triangle. 
\end{example}

The observation below is the main ingredient to proving the nonpartitionability of $B_{25, 84}$.
\begin{lemma}\label{lem:48copies}
        Suppose $B_{25, 84}$ admits a partitioning $B_{25, 84} = \bigsqcup_{F \in \cF(B_{25, 84})}I_F$. For any $i \in \{0, \dots, 5\}$, if $4_i\ 8_i$ is matched to $\bar{Q}_i$, then $8_i$ is also matched to $\bar{Q}_i$. If $2_i\ 6_i$ is matched to $\bar{Q}_i$, then $6_i$ is also matched to $\bar{Q}_i$.
\end{lemma}
\begin{proof}
If $4_i\ 8_i \in I_{4_i5_i7_i8_i}$, then 
    \[
    8_i = 4_i\ 8_i \ \cap \ 5_i\ 7_i\ 8_i \in I_{4_i\ 5_i\ 7_i\ 8_i},
    \]
    since $5_i\ 7_i\ 8_i$ is a boundary triangle and must be matched to $4_i\ 5_i\ 7_i\ 8_i$. 
    
    If  $4_i\ 8_i \notin I_{4_i\ 5_i\ 7_i\ 8_i}$, then
    \[
    4_i\ 8_i \in I_{1_i\ 4_i\ 5_i\ 8_i} \text{ or } I_{1_i\ 4_i\ 8_i\ 9_i}.
    \]
    Meanwhile, 
    \[
    1_i\ 8_i \in I_{1_i\ 4_i\ 5_i\ 8_i} \text{ or } I_{1_i\ 4_i\ 8_i\ 9_i} \text{ or } I_{1_i\ 5_i\ 8_i\ 9_i}.
    \]
    The first two options would imply 
    \[
    8_i = 1_i\ 8_i \ \cap \ 4_i\ 8_i \in I_{1_i\ 4_i\ 5_i\ 8_i} \text{ or } I_{1_i\ 4_i\ 8_i\ 9_i}
    \]
    by the reasoning in the proof of \cref{lem:Qnonpart} for $4\ 5,\ 5\ 7$. The last option would imply 
    \[
    8_i = 1_i\ 8_i\  \cap\ 5_i\ 8_i\ 9_i \in  I_{1_i\ 5_i\ 8_i\ 9_i}, 
    \]
    since $5_i\ 8_i\ 9_i$ is a boundary triangle. 

    Therefore, $8_i$ must be matched to $\bar{Q}_i$. The second part of the statement follows by applying the automorphism $\tau = (0\ 7)(2\ 4)(6\ 8)$ to the above argument.
\end{proof}

\begin{theorem}\label{thm:b25nonpart}
    The ball $B_{25, 84}$ is not partitionable.
\end{theorem}
\begin{proof}
    Suppose for contradiction that $B_{25, 84}$ admits a partitioning $B_{25, 84} = \bigsqcup_{F \in \cF(B_{25, 84})}I_F$. By \cref{lem:Qnonpart2648}, for each $i \in \{2,3,4,5\}$, at least one of the edges $2_i\ 6_i$ and $4_i\ 8_i$ must be matched to $\bar{Q}_i$. Observe that 
    \[
    2_2\ 6_2 = 2_4\ 6_4 = 4\ 8 \quad \text{and} \quad 4_2\ 8_2 = 4_4\ 8_4 = 3\ 7,
    \]
    so exactly one of the two edges is matched to $\bar{Q}_2$ and the other to $\bar{Q}_4$. The situation is analogous for $\bar{Q}_3$ and $\bar{Q}_5$. By the symmetries $\phi_5\phi_4^{-1}\phi_3\phi_2^{-1}\tau$ and $\phi_5\phi_3^{-1}\phi_4\phi_2^{-1}\phi_1\phi_0^{-1}$, we only need to discuss the two cases below.

    {\bf Case 1.} $4_2\ 8_2$ is matched to $\bar{Q}_2$ and $4_3\ 8_3$ is matched to $\bar{Q}_3$. Notice that $8_2 = 8_3 = 3$. 

    {\bf Case 2.} $4_2\ 8_2$ is matched to $\bar{Q}_2$ and $4_5\ 8_5$ is matched to $\bar{Q}_5$. Notice that $8_2 = 8_5 = 3$.

    In both cases, \cref{lem:48copies} implies that $8_i = 8_{i'}$ is matched to two different components $\bar{Q}_i$ and $\bar{Q}_{i'}$, which is a contradiction.
\end{proof}

\subsection{An infinite family}
\begin{figure}[h]
    \centering
    \scalebox{0.8}{

\begin{tikzpicture}[thick]
  \draw (-1,0) coordinate (L) circle (1) node {$\bar{Q}_0$};
  \draw (1,0) coordinate (R) circle (1) node {$\bar{Q}_1$};

  \foreach \side/\a/\parent/\first/\second in {
    L/140/$\bar{Q}_{00} = \bar{Q}_{2}$/$\bar{Q}_{000}$/$\bar{Q}_{001}$,
    L/220/$\bar{Q}_{01} = \bar{Q}_{3}$/$\bar{Q}_{010}$/$\bar{Q}_{011}$,
    R/40/$\bar{Q}_{10} = \bar{Q}_{4}$/$\bar{Q}_{100}$/$\bar{Q}_{101}$,
    R/-40/$\bar{Q}_{11} = \bar{Q}_{5}$/$\bar{Q}_{110}$/$\bar{Q}_{111}$}{
    \draw (\side) ++(\a:2) coordinate (P)
          circle (1) node{\parent};
          
    \foreach \b/\labeltext in {\a-40/\first,\a+40/\second}{
      \draw (P) ++({\b}:2) circle (1)
            node{\labeltext};
            
    \foreach \d in {3.2,3.3,3.4}
        \fill (P) ++({\b}:\d) circle (.6pt);
    }
  }
\end{tikzpicture}
}
    \caption{The ball $\cB^k$ is obtained by gluing $k$ layers of copies of $\bar{Q}$ together, mimicking the steps of extending a binary tree centered at $\bar{Q}_0 \cup \bar{Q}_1$.}
    \label{fig:bk}
\end{figure}
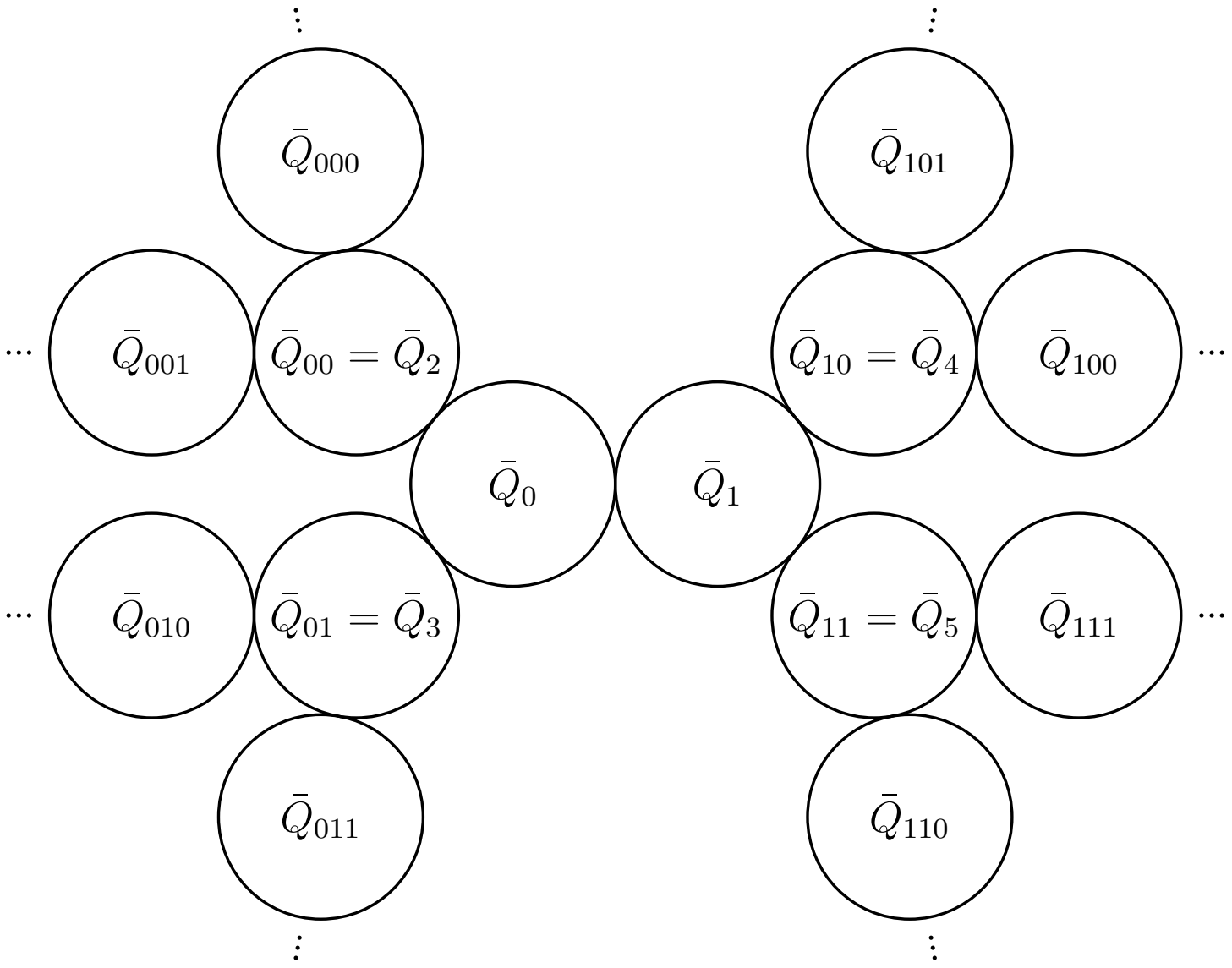

We now extend the construction of $B_{25, 84}$ to an infinite family of nonpartitionable $3$-balls. The idea is to think of $B_{25, 84}$ as a tree of copies of $\bar{Q}$, with $\bar{Q}_0 \cup \bar{Q}_1$ as the root and four leaves $\bar{Q}_2, \bar{Q}_3, \bar{Q}_4, \bar{Q}_5$. We can grow this tree by gluing new copies of $\bar{Q}$ to the current leaves symmetrically, as shown in \cref{fig:bk}.

\begin{definition}[$\{\cB^k\}_{k \ge 1}$]\label{def:bk} Let $\cB^1 = \bar{Q}_0 \cup \bar{Q}_1$ and $\cB^2 = B_{25, 84}$. Moreover, let 
\[
\begin{array}{llll}
\bar{Q}_{00} \coloneq \bar{Q}_2, &\bar{Q}_{01} \coloneq \bar{Q}_3, &\bar{Q}_{10} \coloneq \bar{Q}_4, &\bar{Q}_{11} \coloneq \bar{Q}_5,\\
\phi_{00} \coloneq \phi_2, &\phi_{01} \coloneq \phi_3, &\phi_{10} \coloneq \phi_4, &\phi_{11} \coloneq \phi_5.
\end{array}
\]
For $J \in \{0, 1\}^k$, let $N(J)$ denote the integer whose binary representation is $J$. Let $k > 2$ and $J \in \{0, 1\}^{k-1}$. Define vertex maps $\phi_{J0}$ and $\phi_{J1}$ on $\{0, \dots, 9\}$ by
\begin{equation}\label{eq:vertmapinfinite}
\begin{aligned}
    \begin{array}{*{6}{l}}
    \phi_{J0}(0, \dots, 9) =(\phi_J(9), &{\bf 3 \cdot 2^k + 6N(J) + 1},\ \phi_J(8),\ \phi_J(5),\ \phi_J(7),\\
    &{\bf 3 \cdot 2^k + 6N(J) + 2},\ \phi_J(4),\ \phi_J(1),\ \phi_J(3),\ {\bf 3 \cdot 2^k + 6N(J) + 3}),\\
    \phi_{J1}(0, \dots, 9) = (\phi_J(9), &{\bf 3 \cdot 2^k + 6N(J) + 4},\ \phi_J(6),\ \phi_J(5),\ \phi_J(0), \\
    &{\bf 3 \cdot 2^k + 6N(J) + 5},\ \phi_J(2),\ \phi_J(1),\ \phi_J(3),\ {\bf 3 \cdot 2^k + 6N(J) + 6}).
\end{array}
\end{aligned}
\end{equation}
\end{definition}
Note that the maps coincide with (\ref{eq:vertmap}) when $k = 2$. For $i = 1, 2$, let 
\[
\bar{Q}_{Ji} \coloneq \phi_{Ji}(\bar{Q}), \quad A_{Ji} \coloneq \phi_{Ji}(A), \quad Q_{Ji} \coloneq \phi_{Ji}(Q), \quad \text{and} \quad v_{Ji} \coloneq \phi_{Ji}(v) \text{ for } v \in \{0, \dots, 9\}.
\]
Define
\[
\cB^k = \cB^{k-1} \cup \left( \bigcup_{J \in \{0, 1\}^k} \bar{Q}_{J} \right).
\]

\begin{theorem}\label{thm:bknonpart}
    For all $k \ge 2$, the ball $\cB^k$ is constructible but not partitionable. 
\end{theorem}
\begin{proof}
We prove that $\cB^k$ is a constructible ball by induction using the same argument as in \cref{ex:25vert} for the base case $\cB^2 = B_{25, 84}$. Suppose $\cB^{k-1}$ is a constructible ball for some $k > 2$. We glue new balls $\{\bar{Q}_{J}\}_{J \in \{0, 1\}^k}$ in the lexicographic order on $\{0, 1\}^k$. At each step, $\bar{Q}_{J}$ intersects the existing complex at $A_J$, which is an induced complex of $\bar{Q}_{J}$. Indeed, the vertices $1_J, 5_J, 9_J$ are new by simple counting: in $\cB^{k-1}$, there are $\sum_{i = 1}^{k-1} 2^i = 2^k - 2$ copies of $\bar{Q}$, contributing to $10 + 3(2^k - 2 - 1) = 3\cdot 2^k + 1$ vertices. Let $J'$ be the leftmost $k-1$ bits of $J$. There are $N(J')$ strings in $\{0, 1\}^{k-1}$ lexicographically preceding $J'$, each introducing $6$ vertices. This gives $3\cdot 2^k + 6N(J')+1$ vertices, indexed by $\{0, \dots, 3\cdot 2^k + 6N(J')\}$. 

Let $k > 2$. We show that $\cB^k$ is not partitionable using \cref{lem:48copies} (the statement holds after replacing $B_{25, 84}$ with $\cB^k$ and $i \in \{0, \dots, 5\}$ with $J \in \{0, 1\}^k$, by the same argument). Specifically, suppose $\cB^k$ admits a partitioning. We will find distinct $J, J' \in \{0, 1\}^k$ such that

\noindent
\begin{minipage}[c]{0.46\linewidth}
    \begin{equation}\label{eq:infinite48match}
        \begin{cases}
            4_J\ 8_J
            \text{ is matched to } \bar{Q}_J \\
            4_{J'}\ 8_{J'}
            \text{ is matched to } \bar{Q}_{J'} \\
            8_J = 8_{J'}
        \end{cases}
    \end{equation}
\end{minipage}%
\quad or 
\begin{minipage}[c]{0.46\linewidth}
    \begin{equation}\label{eq:infinite26match}
        \begin{cases}
            2_J\ 6_J
            \text{ is matched to } \bar{Q}_J \\
            2_{J'}\ 6_{J'}
            \text{ is matched to } \bar{Q}_{J'} \\
            6_J = 6_{J'}
        \end{cases}.
    \end{equation}
\end{minipage}

By \cref{lem:48copies}, (\ref{eq:infinite48match}) would imply that $8_J$ is matched to both $\bar{Q}_J$ and $\bar{Q}_{J'}$, and (\ref{eq:infinite26match}) would imply that $6_J$ is matched to both $\bar{Q}_J$ and $\bar{Q}_{J'}$. This is the desired contradiction.

The rest of the proof is dedicated to finding such a pair. Let $L \in \{0, 1\}^{k-2}$. By applying (\ref{eq:vertmapinfinite}) twice, we obtain 

\begin{equation}\label{eq:vertmapinfinite86}
\begin{array}{*{3}{l}}
    \bar{Q}_{L00}: &8_{L00} = 3_{L0} = 5_L,
    &6_{L00} = 4_{L0} = 7_L.\\
    \bar{Q}_{L01}: &8_{L01} = 3_{L0} = 5_L,
    &6_{L01} = 2_{L0} = 8_L.\\
    \bar{Q}_{L10}: &8_{L10} = 3_{L1} = 5_L,
    &6_{L10} = 4_{L1} = 0_L.
\end{array}
\end{equation}
Let $L' \in \{0, 1\}^{k-3}$ (with $L' = \emptyset$ when $k = 3$) and consider 
\begin{equation}\label{eq:sixpairs}
\begin{array}{*{3}{l}}
\bar{Q}_{L'000}, & \bar{Q}_{L'001}, & \bar{Q}_{L'010},\\
\bar{Q}_{L'100}, & \bar{Q}_{L'101}, & \bar{Q}_{L'110}.
\end{array}
\end{equation}
By (\ref{eq:vertmapinfinite86}), vertex $8$ gets mapped to the same vertex across every row of (\ref{eq:sixpairs}). Moreover, by (\ref{eq:vertmap}) when $k = 3$ and by (\ref{eq:vertmapinfinite}) when $k > 3$, for $v \in \{0, 7, 8\}$, 
\[
v_{L'0} = v_{L'1}.
\]
Therefore, vertex $6$ gets mapped to the same vertex across every column of (\ref{eq:sixpairs}).

If we can find $\bar{Q}_J$ and $\bar{Q}_{J'}$ in the same row of (\ref{eq:sixpairs}) such that $4_J\ 8_J$ is matched to $\bar{Q}_J$ and $4_{J'}\ 8_{J'}$ is matched to $\bar{Q}_{J'}$, then we are done. If not, then in each row, at least two copies of $\bar{Q}$ do not have their copies of $4\ 8$ matched to them. By \cref{lem:Qnonpart2648}, they must instead have their copies of $2\ 6$ matched to them. By the pigeonhole principle, there exist $\bar{Q}_J$ and $\bar{Q}_{J'}$ in the same column of (\ref{eq:sixpairs}) such that $2_J\ 6_J$ is matched to $\bar{Q}_J$ and $2_{J'}\ 6_{J'}$ is matched to $\bar{Q}_{J'}$. 
\end{proof}

\subsection{Two $12$-vertex examples}
We present two $12$-vertex nonpartitionable $3$-balls $B_{12, 31}^a$ and $B_{12, 31}^b$. These are obtained by performing stellar subdivisions and welds on $B_{25, 84}$. All their vertices are inherited from $B_{25, 84}$ and we keep their labeling. 

\begin{figure}[h]
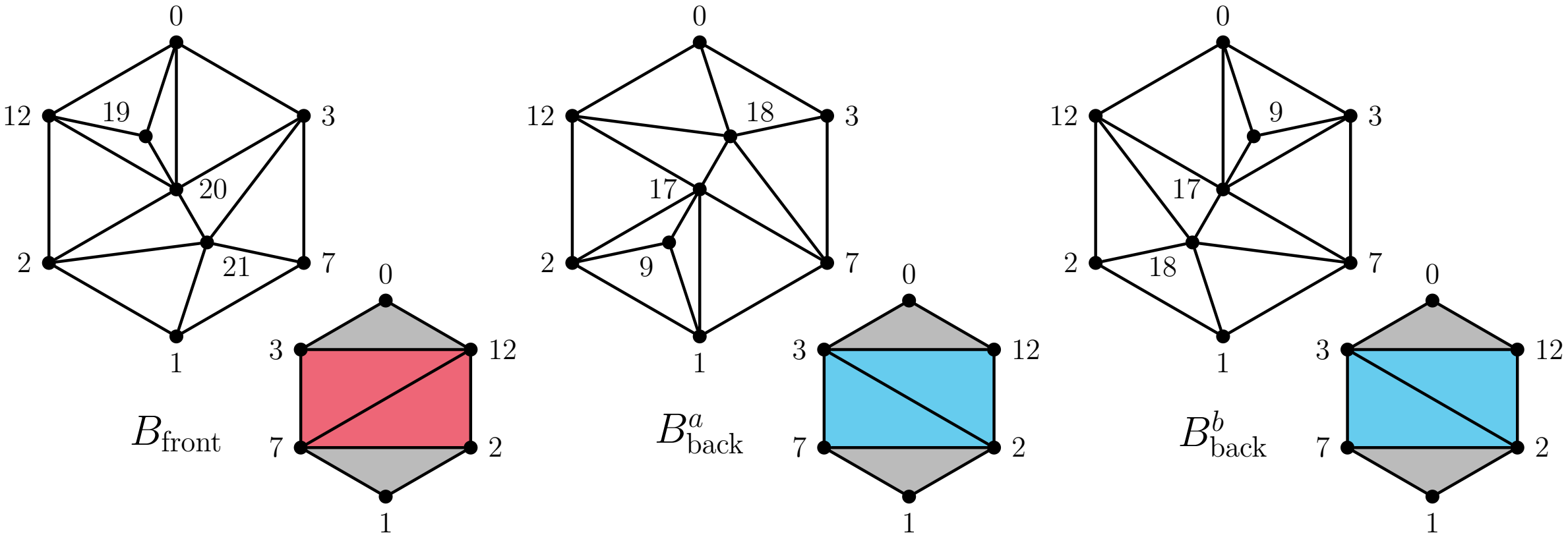

    \centering
    \scalebox{0.7}{
\begin{tikzpicture}[line cap=round,
    line join=round,
    v/.style={circle,fill=black, inner sep=2pt},
    blk/.style={black, very thick}
    ]

\begin{scope}[shift={(0,0)}]
\input{figures/front}
\node[font=\Large] at (0, -3.5){$B_{\text{front}}$};
\end{scope}

\begin{scope}[shift={(7.5,0)}]
\input{figures/backa}
\node[font=\Large] at (0, -3.5){$B_{\text{back}}^a$};
\end{scope}

\begin{scope}[shift={(15,0)}]
\input{figures/backb}
\node[font=\Large] at (0, -3.5){$B_{\text{back}}^b$};
\end{scope}
\end{tikzpicture}
}
    \caption{The boundary complexes of $\Bf$, $\Bb^a$, and $\Bb^b$ with views from front and back. In $B_{12, 31}^a$ (resp., $B_{12, 31}^b$), the triangles shared by $\Bf$ and $\Bb^a$ (resp., $\Bb^b$) are highlighted in gray, those shared by $\Bf$ and $\Bc$ are in red, and those shared by $\Bc$ and $\Bb^a$ (resp., $\Bb^b$) are in blue.}
    \label{fig:frontbackab}
\end{figure}

\begin{example}[$B_{12, 31}^a$]\label{ex:12verta}
The ball $B_{12, 31}^a$ has vertex set $\{0, 1, 2, 3, 7, 9, 12, 17, 18, 19, 20, 21\}$ and can be obtained by gluing three shellable balls together. The ``central" ball $\Bc$ is the simplex on $\{2, 3, 7, 12\}$. Its triangles $2\ 7\ 12,\ 3\ 7\ 12$ are glued to a ``front" ball $\Bf$, and $2\ 3\ 7,\ 2\ 3\ 12$ are glued to a ``back" ball $\Bb^a$.

The facets of $\Bf$, listed in a shelling order, are 
\begin{equation}\label{eq:frontfacets}
    \begin{array}{*{5}{l}}
    {\bf 0\ 3}\ 7\ {\bf 20}, &{\bf 0}\ 7\ {\bf 19\ 20}, &{\bf 0}\ 7\ {\bf 12}\ {\bf 19}, &1\ 7\ 12\ 19, &{\bf 1\ 7}\ 19\ {\bf 21}, \\
    
    {\bf 1\ 2}\ 19\ {\bf 21}, &3\ 7\ 19\ 20, &{\bf 3\ 7}\ 19\ {\bf 21}, &{\bf 3}\ 19\ {\bf 20\ 21}, &{\bf 2}\ 19\ {\bf 20\ 21}, \\
    1\ 2\ 19\ 20, &1\ {\bf 12\ 19\ 20}, &1\ {\bf 2\ 12}\ {\bf 20}, & \mathit{0}\ \underline{\mathit{3}\ 7\ \mathit{12}}, &\mathit{1}\ \underline{\mathit{2\ 7}\ 12}.
    \end{array}
\end{equation}
Among the boundary triangles of $\Bf$, those glued to $\Bc$ are underlined, those glued to $\Bb^a$ ($0\ 3\ 12$ and $1\ 2\ 7$) are italicized, and the rest are highlighted in boldface. 

Let $\Bb^a \coloneq \phi^a(\Bf)$, where $\phi^a$ maps the vertices of $\Bf$ by 
\[
\phi^a(0, 1, 2, 3, 7, 12, 19, 20, 21) = (1, 0, 12, 7, 3, 2, 9, 17, 18). 
\]
Therefore, $\Bb^a$ is also a shellable ball, and $\partial \Bb^a = \phi^a(\partial \Bf)$. Applying $\phi^a$ to (\ref{eq:frontfacets}), we obtain the facet list of $\Bb^a$:
\begin{equation*}
    \begin{array}{*{5}{l}}
    {\bf 1\ 7}\ 3\ {\bf 17}, &{\bf 1}\ 3\ {\bf 9\ 17}, &{\bf 1}\ 3\ {\bf 2}\ {\bf 9}, &0\ 3\ 2\ 9, &{\bf 0\ 3}\ 9\ {\bf 18}, \\
    {\bf 0\ 12}\ 9\ {\bf 18}, &7\ 3\ 9\ 17, &{\bf 7\ 3}\ 9\ {\bf 18}, &{\bf 7}\ 9\ {\bf 17\ 18}, &{\bf 12}\ 9\ {\bf 17\ 18}, \\
    0\ 12\ 9\ 17, &0\ {\bf 2\ 9\ 17}, &0\ {\bf 12\ 2}\ {\bf 17}, & \mathit{1}\ \underline{\mathit{7}\ 3\ \mathit{2}}, &\mathit{0}\ \underline{\mathit{12\ 3}\ 2}.
    \end{array}
\end{equation*}
Again, the boundary triangles glued to $\Bc$ are underlined, those glued to $\Bf$ ($0\ 3\ 12$ and $1\ 2\ 7$) are italicized, and the rest are highlighted in boldface. Let $B_{12, 31}^a\coloneq \Bf \cup \Bc \cup \Bb^a$. One can check with \cref{fig:frontbackab} and the shellability of the components that $B_{12, 31}^a$ is a constructible ball. It has $f$-vector
\[
f(B_{12, 31}^a) = (1, 12, 52, 72, 31).
\]
By construction, $B_{12, 31}^a$ has the automorphism
\begin{equation*}
\sigma^a\coloneq (0\ 1)(2\ 12)(3\ 7)(9\ 19)(17\ 20)(18\ 21).
\end{equation*}
\end{example}

\begin{example}[$B_{12, 31}^b$]\label{ex:12vertb}
The construction of $B_{12, 31}^b$ is analogous to that of $B_{12, 31}^a$. We replace $\Bb^a$ with $\Bb^b \coloneq \phi^b(\Bf)$, where 
\[
\phi^b(0, 1, 2, 3, 7, 12, 19, 20, 21) = (0, 1, 7, 12, 2, 3, 9, 17, 18). 
\]
The facets of $\Bb^b$ are
\begin{equation*}
    \begin{array}{*{5}{l}}
    {\bf 0\ 12}\ 2\ {\bf 17}, &{\bf 0}\ 2\ {\bf 9\ 17}, &{\bf 0}\ 2\ {\bf 3}\ {\bf 9}, &1\ 2\ 3\ 9, &{\bf 1\ 2}\ 9\ {\bf 18}, \\
    
    {\bf 1\ 7}\ 9\ {\bf 18}, &12\ 2\ 9\ 17, &{\bf 12\ 2}\ 9\ {\bf 18}, &{\bf 12}\ 9\ {\bf 17\ 18}, &{\bf 7}\ 9\ {\bf 17\ 18}, \\
    
    1\ 7\ 9\ 17, &1\ {\bf 3\ 9\ 17}, &1\ {\bf 7\ 3}\ {\bf 17}, & \mathit{0}\ \underline{\mathit{12}\ 2\ \mathit{3}}, &\mathit{1}\ \underline{\mathit{7\ 2}\ 3}.
    \end{array}
\end{equation*}
Let $B_{12, 31}^b\coloneq \Bf \cup \Bc \cup \Bb^b$. One can check with \cref{fig:frontbackab} and the shellability of the components that $B_{12, 31}^b$ is a constructible ball. It has $f$-vector
\[
f(B_{12, 31}^a) = (1, 12, 52, 72, 31)
\]
and an automorphism
\begin{equation*}
\sigma^b\coloneq (2\ 7)(3\ 12)(9\ 19)(17\ 20)(18\ 21).
\end{equation*}
The two balls $B_{12, 31}^a$ and $B_{12, 31}^b$ are nonisomorphic. For example, one can check that vertex $1$ is contained in $14$ facets of $B_{12, 31}^b$, while no vertex star of $B_{12, 31}^a$ has $14$ facets.
\end{example}

To show these two $12$-vertex balls are not partitionable, we first prove one useful fact about boundary edges in a partitionable $3$-ball.
\begin{lemma}\label{lem:bdedgelinkpart}
    Let $ab$ be an edge on the boundary of a $3$-ball $B$ with a partitioning $B = \bigsqcup_{F \in \cF(B)}I_F$. Then for a facet $abcd$ containing $ab$, at least one of $abc$ and $abd$ belongs to $I_{abcd}$. 
\end{lemma}
\begin{proof}
In general, for a partitionable complex $\Delta$ and a face $\tau \in \Delta$, a partitioning on $\Delta$ induces a partitioning on $\lk_\Delta(\tau)$ by restricting the face lattice of $\Delta$ to all faces containing $\tau$. This restricted lattice is isomorphic to the face lattice of $\lk_\Delta(\tau)$ by the map $\tau' \mapsto \tau'\setminus \tau$. 

Since $ab$ is an edge on the boundary of the $3$-ball $B$, its link $\lk_{B}ab$ is a path graph. In a partitioning of any path graph, an interval either contains two vertices (when it also contains $\emptyset$) or contains exactly one vertex. Therefore, in any partitioning of $B$, at least one of $abc$ and $abd$ is matched to $abcd$.
\end{proof}

\begin{theorem}
    The balls $B_{12, 31}^a$ and $B_{12, 31}^b$ are not partitionable.
\end{theorem}
\begin{proof}
Suppose for contradiction that $B_{12, 31}^a$ admits a partitioning $B_{12, 31}^a = \bigsqcup_{F \in \cF(B_{12, 31}^a)}I_F$. As before, the main strategy is to eliminate possibilities using boundary faces, and the fact that Boolean intervals are closed under intersection. 

We analyze the matching of the faces $2\ 12, \ 3\ 7, \ 0\ 3\ 12, \ 1\ 2\ 7$ of $\Bf \cap \Bb^a$ and $\Bf \cap \Bb^b$ to establish the desired contradiction. 
\begin{claim}\label{clm:bfrontmatching}
    One of the following statements hold:
    \begin{itemize}
        \item Both $2\ 12$ and $1\ 2\ 7$ are matched to $\Bf$.
        \item Both $3\ 7$ and $0\ 3\ 12$ are matched to $\Bf$.
    \end{itemize}
\end{claim}
\begin{proof}[Proof of \cref{clm:bfrontmatching}]
\hfill\\
{\bf Case 1.} Suppose $3\ 7\ 20 \notin I_{3\ 7\ 19\ 20}$. Then $7\ 20 \notin I_{3\ 7\ 19\ 20}$ and 

    \begin{equation*}
        7\ 20 \in I_{0\ 3\ 7\ 20} \text{ or } I_{0\ 7\ 19\ 20}.
    \end{equation*}
    Meanwhile,
    \begin{equation*}
        0\ 20 \in I_{0\ 3\ 7\ 20} \text{ or } I_{0\ 7\ 19\ 20}.
    \end{equation*}
    Combining these, we obtain
    \begin{equation}\label{eq:20matched_clm}
        20 = 7\ 20 \ \cap \ 0\ 20 \in I_{0\ 3\ 7\ 20} \text{ or } I_{0\ 7\ 19\ 20}.
    \end{equation}
    Now consider the matching of $1\ 20$. The possibilities are 
    \begin{equation*}
        1\ 20 \in I_{1\ 2\ 12\ 20} \text{ or } I_{1\ 2\ 19\ 20} \text{ or } I_{1\ 12\ 19\ 20}.
    \end{equation*}
    The first and third intervals contain respectively the boundary triangles $2\ 12\ 20$ and $12\ 19\ 20$, both of which intersect $1\ 20$ at only $20$. Therefore, if $1\ 20$ were matched to $1\ 2\ 12\ 20$ or $1\ 12\ 19\ 20$, the vertex $20$ must have been matched to the same facet, contradicting (\ref{eq:20matched_clm}). This leads to
    \begin{equation*}
        1\ 20 \in I_{1\ 2\ 19\ 20}\implies 1\ 2\ 20 \in I_{1\ 2\ 19\ 20} \implies 1\ 2\ 20 \notin I_{1\ 2\ 12\ 20} \implies 1\ 2\ 12 \in I_{1\ 2\ 12\ 20}. 
    \end{equation*}
    The last implication is given by applying \cref{lem:bdedgelinkpart} to the boundary edge $1\ 2$. Therefore, 
    \[
    2\ 12 = 1\ 2\ 12 \ \cap \ 2\ 12\ 20 \in I_{1\ 2\ 12\ 20} \subseteq \Bf. 
    \]
    This in turn implies that $1\ 2\ 12 \notin I_{1\ 2\ 7\ 12}$. By applying \cref{lem:bdedgelinkpart} to $1\ 2$ again, we obtain
    \[
    1\ 2\ 7 \in I_{1\ 2\ 7\ 12} \subseteq \Bf.
    \]

    {\bf Case 2.} Suppose $3\ 7\ 20 \in I_{3\ 7\ 19\ 20}$. Among the facets of $\Bf$ containing $3\ 7$ are $3\ 7\ 19\ 20$ and $3\ 7\ 19\ 21$. As a boundary triangle, $3\ 7\ 21$ must be matched to $3\ 7\ 19\ 21$. Therefore, 
    \[
    3\ 7 = 3\ 7\ 19 \ \cap \ 3\ 7\ 20 \in I_{3\ 7\ 19\ 20} \quad \text{or} \quad 3\ 7 = 3\ 7\ 19 \ \cap \ 3\ 7\ 21 \in I_{3\ 7\ 19\ 21}.
    \]
    Moreover, $3\ 7\ 20 \notin I_{0\ 3\ 7\ 20}$ implies $0\ 3\ 7 \in I_{0\ 3\ 7\ 20}$ by applying \cref{lem:bdedgelinkpart} to the boundary edge $3\ 7$. So $0\ 3\ 7 \notin I_{0\ 3\ 7\ 12}$. Now apply \cref{lem:bdedgelinkpart} to $0\ 3$, we obtain 
    \[
    0\ 3\ 12 \in I_{0\ 3\ 7\ 12} \subseteq \Bf.
    \]

Thus the two possible matchings of $3\ 7\ 20$ lead to the two possibilities in the statement. 
\end{proof}
By applying the automorphism $\sigma^a$ to \cref{clm:bfrontmatching}, we also know that one of the following statements hold:
\begin{itemize}
    \item Both $12\ 2$ and $0\ 12\ 3$ are matched to $\Bb^a$.
    \item Both $7\ 3$ and $1\ 7\ 2$ are matched to $\Bb^a$.
\end{itemize}
This is a contradiction to \cref{clm:bfrontmatching}. Therefore, $B_{12,31}^a$ is not partitionable.

By applying the automorphism $\sigma^b$ to \cref{clm:bfrontmatching}, one of the following statements hold:
\begin{itemize}
    \item Both $7\ 3$ and $1\ 7\ 2$ are matched to $\Bb^b$.
    \item Both $12\ 2$ and $0\ 12\ 3$ are matched to $\Bb^b$.
\end{itemize}
This leads to the same contradiction, showing that $B_{12,31}^b$ is not partitionable either. 
\end{proof}

\begin{remark}\label{rem:interior}
    We can modify all examples in this section to contain arbitrarily many interior vertices while still being nonpartitionable. To see this, notice that in the proof of \cref{thm:bknonpart}, the obstruction to the partitionability of $\cB^k$ comes solely from the ``outermost layer" $\bigcup_{J \in \{0, 1\}^k} \bar{Q}_{J}$. Therefore, we can replace $\cB^{k-1}$ with any $3$-ball with the same boundary $\partial \cB^{k-1}$ without removing the obstruction. Similarly, the proof of nonpartitionability of $B_{12, 31}^a$ and $B_{12, 31}^b$ depends only on $\Bf$, $\Bb^a$, and $\Bb^b$, so we can replace $\Bc$ with any ball with the same boundary.
\end{remark}

A (not necessarily pure) $d$-dimensional simplicial complex $\Delta$ is \emph{non-evasive} if either $\Delta$ is a simplex, or $d \ge 1$ and there is a vertex in $\Delta$ such that its deletion $\del_\Delta v$ and link $\lk_\Delta v$ are both non-evasive. Non-evasiveness implies collapsibility, and is strictly stronger than collapsibility for $3$-balls \cite{MR3104529}. We refer the reader to \cite{MR3104529} for more discussions on collapsibility, evasiveness, and their connections to other decomposibility properties such as vertex-decomposability and shellability. For a set $X$ of faces, let $\comp{X}$ denote the simplicial complex generated by $X$. 
\begin{remark}\label{rem:collapseevasive}
    Constructible $3$-balls are locally constructible and thus collapsible by \cite[Corollary 3.14]{MR2810852}. Therefore, all examples in this section are collapsible. In fact, they are non-evasive. For $\cB^k$, let $J \in \{0, 1\}^k$ and check that removing $5_J, 1_J, 9_J$ successively reduces $\bar{Q}_J$ to $A_J$. Moreover, since the vertices $5_J, 1_J, 9_J$ are exclusive to $\bar{Q}_J$, 
    \begin{align*}
        &\lk_{\cB^k}5_J = \lk_{\bar{Q}_J}5_J,\\
        &\lk_{\del_{\cB^k} 5_J}1_J = \lk_{\del_{\bar{Q}_J} 5_J}1_J = \comp{2_J\ 4_J\ 9_J,\ 2_J\ 6_J\ 9_J,\ 4_J\ 8_J\ 9_J,\ 0_J\ 2_J\ 3_J,\ 2_J\ 3_J\ 4_J,\ 3_J\ 4_J\ 7_J},\\
        &\lk_{\del_{\cB^k} 1_J\ 5_J}9_J = \lk_{\del_{\bar{Q}_J} 1_J\ 5_J}9_J = \comp{2_J\ 4_J,\ 2_J\ 6_J,\ 4_J\ 8_J}.
    \end{align*}
    These links are all $1$- or $2$- dimensional balls and hence non-evasive. Therefore, removing $5_J, 1_J, 9_J$ for $J \in \{0, 1\}^k$ to reduce $\cB^k$ to $\cB^{k-1}$ and repeating the process inductively shows that $\cB^k$ is non-evasive. For both $B_{12, 31}^a$ and $B_{12, 31}^b$, check that removing $20, 19, 21, 17, 9, 18, 0, 1$ successively shows that they are non-evasive. 
\end{remark}

\section{Simplicial operations and partitionability}\label{sec:operations}
In this section, we discuss how taking links, stars, joins, and performing stellar moves affect partitionability. A significant portion of this section has been included in the author's dissertation \cite[Section 6.1]{yangphdthesis2026}. We repeat the observations here for completeness.

\subsection{Links, stars, and joins}
\begin{proposition}\label{prop:link}
    All links of a partitionable simplicial complex are partitionable. 
\end{proposition}
\begin{proof}
    In addition to the direct argument in the proof of \cref{lem:bdedgelinkpart}, this also follows from the definition of signability of posets \cite{MR1384886}, which is equivalent to partitionability. 
\end{proof}

Therefore, by repeatedly coning the balls of $\{\cB^k\}_{k \ge 2}$, we obtain nonpartitionable but constructible balls of all dimensions higher than two, proving \cref{thm:infinitefam}. In fact, we can vary the combinatorial types of the nonpartitionable balls even more by the following stronger statement, which draws parallel with how the joining operation interacts with shellability.

\begin{proposition}\label{prop:starprod}
    Let $\Delta$ and $\Gamma$ be simplicial complexes. Then their join $\Delta \ast \Gamma$ is partitionable if and only if both $\Delta$ and $\Gamma$ are partitionable. 
\end{proposition}
\begin{proof}
    The only if direction follows from \cref{prop:link}: let $F \in \cF(\Delta)$ and $T \in \cF(\Gamma)$. Then $\Gamma = \lk_{\Delta \ast \Gamma} F$ and $\Delta = \lk_{\Delta \ast \Gamma} T$. 

    For the if direction, suppose both $\Delta$ and $\Gamma$ are partitionable. Let $\bigsqcup_{F \in \cF(\Delta)} [R(F), F]$ be a partitioning of $\Delta$ and $\bigsqcup_{T\in \cF(\Gamma)} [R(T), T]$ be a partitioning of $\Gamma$. The facets of $\Delta \ast \Gamma$ are of the form $F \cup T$ for some $F \in \cF(\Delta)$ and $T \in \cF(\Gamma)$. We show that 
    \[
    \left\{[R(F) \cup R(T), F \cup T]\right\}_{F \in \cF(\Delta), T \in \cF(\Gamma)}
    \]
    is a partitioning of $\Delta \ast \Gamma$. 

    To see that $\bigcup_{F \in \cF(\Delta), T \in \cF(\Gamma)} [R(F) \cup R(T), F \cup T]$ covers $\Delta \ast \Gamma$, consider an arbitrary face $f \cup t \in \Delta \ast \Gamma$ with $f \in \Delta$ and $t \in \Gamma$. There exist $F \in \cF(\Delta)$ and $T \in \cF(\Gamma)$ such that $f \in [R(F), F]$ and $t \in [R(T), T]$. Clearly, $R(F) \cup R(T) \subseteq f \cup t \subseteq F \cup T$. 

    To see that the intervals are pairwise disjoint, suppose $f \cup t \in [R(F) \cup R(T), F \cup T] \cap [R(F') \cup R(T'), F' \cup T']$. Then $f \in [R(F), F] \cap [R(F'), F']$ and $t \in [R(T), T] \cap [R(T'), T']$. This forces $F = F'$ and $T = T'$ by the partitionability of $\Delta$ and $\Gamma$. 
\end{proof}
The join of two possibly relative simplicial complexes $\Delta$ and $\Gamma$ can be defined as usual: $\Delta \ast \Gamma = \{\sigma \cup \tau: \sigma \in \Delta, \tau \in \Gamma\}$, and it is a relative complex. The argument for the if direction of \cref{prop:starprod} applies to relative complexes.  
\begin{proposition}\label{prop:starprodrel}
    If $\Delta$ and $\Gamma$ are partitionable (possibly relative) simplicial complexes, then their join $\Delta \ast \Gamma$ is partitionable.
\end{proposition}





Combining Propositions \ref{prop:link} and \ref{prop:starprod}, we see that
\begin{corollary}
    All stars of a partitionable simplicial complex are partitionable.
\end{corollary}

\subsection{Stellar subdivisions and welds}
All nonpartitionable balls presented in this paper are constructible, and are thus PL balls \cite[Theorem 11.4]{MR1373690}. By stellar subdivision theory (see, for example, \cite{MR1734414}), there exists a sequence of stellar moves that brings each of these nonpartitionable balls to a simplex of the same dimension, which is trivially partitionable. Therefore, stellar moves do not preserve partitionability. 

\begin{remark}
    The same conclusion can already be drawn from the nonpartitionable complex $C_3$ in \cite[Theorem 3.5]{MR3519473}, which is obtained by gluing together three copies of $\bar{Q}$ along $A$. By \cite[Theorem 3.6]{MR1734414}, there exists a sequence of stellar moves at only interior faces that transforms $\bar{Q}$ into $v \ast \partial \bar{Q}$, where $v$ is a new vertex. Let $C_3'$ be the complex obtained by gluing three copies of $v \ast \partial \bar{Q}$ along $A$ (which is still induced in each copy). In particular, $C_3'$ can be obtained from $C_3$ by performing the same sequence of stellar moves on all three copies of $\bar{Q}$. Moreover, $C_3'$ is shellable. Indeed, all $2$-spheres are extendably shellable \cite{MR500687}, which means there exists a shelling of $\partial \bar{Q}$ that starts with all facets of $A$, or ends with all facets of $A$. This gives a shelling of $C_3'$, so $C_3'$ is partitionable. 
\end{remark}

However, the ``better behaved" part of the stellar moves do preserve partitionability. 
\begin{proposition}
    Stellar subdivisions preserve partitionability.
\end{proposition}
\begin{proof}
    Let $\Delta$ be a simplicial complex with a partitioning $\bigsqcup_{F \in \cF(\Delta)} [R(F), F]$. Let $\sigma$ be a nonempty face of $\Delta$ and consider the stellar subdivision at $\sigma$ by introducing a new vertex $a$ in the interior of $\sigma$. Let $\partial \sigma \coloneq 2^\sigma \setminus \{\sigma\}$, the boundary of the simplex generated by $\sigma$. Moreover, assume $|\sigma| = k$ and let $\tau_1, \dots, \tau_k$ be facets of $\partial \sigma$. We would like to show that 
    \begin{equation}\label{eq:stellarexpression}
        \Delta'\coloneq (\Delta \setminus \st_\Delta \sigma) \cup (a \ast \partial \sigma \ast \lk_\Delta \sigma)
    \end{equation}
    is partitionable. Let $F \in \cF(\Delta) \cap \st_\Delta \sigma$. In $\Delta'$, the facet $F$ is replaced by 
    \[
    F_1\coloneq a \cup \tau_1\cup (F\setminus \sigma),\ \dots,\ F_k\coloneq a \cup \tau_k \cup (F\setminus \sigma).
    \]
    Observe that the relative complex $[R(F), F]$ is isomorphic to the simplex $[\emptyset, F\setminus R(F)]$, so $[R(F), F]\setminus F$ has a relative shelling that starts with its facets
    \[
    \tau_1\cup (F\setminus \sigma),\ \dots,\ \tau_k \cup (F\setminus \sigma).
    \]
    Let $R_i$ denote the minimal new face added at step $i$ of this shelling. The partitioning induced by the shelling is
    \[
    [R(F), F]\setminus F = \bigsqcup_{i = 1}^k [R_i, \tau_i \cup (F\setminus \sigma)].
    \]
    By \cref{prop:starprodrel}, the join $([R(F), F]\setminus F) \ast [\emptyset, a]$ is partitionable, with intervals
    \[
    [R_i, a \cup \tau_i \cup (F\setminus\sigma)] = [R_i, F_i] \quad \text{for} \quad i \in [k].
    \]
    Let 
    \[
    \cI_F \coloneq \bigsqcup_{i = 1}^k [R_i, F_i] = ([R(F), F]\setminus F) \ast [\emptyset, a].
    \]
    To see that the sets in $\{\cI_F\}_{F \in \cF(\Delta) \cap \st_\Delta \sigma}$ are pairwise disjoint, suppose $\tau \in \cI_F \cap \cI_T$ for $F,\ T \in \cF(\Delta) \cap \st_\Delta \sigma$. Then 
    \[
    \tau \in \left(([R(F), F]\setminus F) \ast [\emptyset, a]\right) \cap \left(([R(T), T]\setminus T) \ast [\emptyset, a]\right).
    \]
    This forces $F = T$ since $[R(F), F] \cap [R(T), T] = \emptyset$. Similarly, $\cI_F$ is disjoint from $[R(T), T]$ for any $F \in \cF(\Delta) \cap \st_\Delta \sigma$ and $T \in \cF(\Delta) \setminus \st_\Delta \sigma$. One can check using (\ref{eq:stellarexpression}) that 
    \[
    \Delta' = \left(\bigsqcup_{T \in \cF(\Delta)\setminus \st_\Delta \sigma} [R(T), T]\right) \sqcup \left(\bigsqcup_{F \in \cF(\Delta) \cap \st_\Delta \sigma}\cI_F\right).
    \]
    Thus it is a partitioning of $\Delta'$.
\end{proof}

Therefore, we conclude that:
\begin{corollary}
    Stellar welds do not preserve partitionability.
\end{corollary}

\section{The search for nonpartitionable spheres}\label{sec:final}



It remains an open question whether all spheres are partitionable. Nonpartitionable spheres must also be nonshellable, and the search for nonshellable PL spheres has turned out to be much more difficult than finding nonshellable PL balls. 

For a while, small examples of constructible but nonshellable balls \cite{nonshellball1, nonshellball2, nonshellball3, Lutz18VertNonshell} have been found and understood. Their nonshellability relies on the fact that every shellable contractible complex must have a free facet. However, spheres are not contractible, so this obstruction does not apply. Instead, Hachimori and Ziegler \cite{MR1785077} showed that a $3$-sphere is not shellable if its $1$-skeleton contains a knot with ``very few edges" relative to the bridge index of the knot. According to this criterion, Benedetti and Lutz \cite{MR2112491, MR3104529} built small spheres with vertex numbers varying between $13$ and $44$. The obstruction given by embedded knots is so strong that the resulting spheres are also nonconstructible. Very recently, Benedetti and Menara \cite{bruno2026} generalized the criterion from embedded knots to links and provided the first example of a constructible but nonshellable sphere. Unfortunately, all nonshellable spheres named in these papers are partitionable (Bruno Benedetti, personal communication). 

Similar to showing nonshellability by a lack of free facets, our proofs of nonpartitionability of balls rely on the matching of boundary faces and therefore cannot be applied to spheres. Two natural attempts to extend our nonpartitionable balls to nonpartitionable spheres fail to work. First, one can try to glue two $d$-balls along their boundary to obtain a $d$-sphere. However, in each of our balls (even the ones with an arbitrary number of interior vertices from \cref{rem:interior}), we can find a facet with all its vertices on the boundary. Thus this gluing process would not yield a valid simplicial complex. Alternatively, given a $d$-ball $B$, one can introduce a new vertex $v$ and build a $d$-sphere $B \cup (\partial B\ast v)$. Kamei \cite{MR2069092} showed that for certain constructible but nonshellable balls, this process yields a shellable sphere. In particular, $B_{12, 31}^a$ (resp., $B_{12, 31}^b$) satisfies the hypothesis of \cite[Theorem 3.2]{MR2069092} by taking $C = \Bf \cup \Bc$ and $C' = \Bb^a$ (resp., $\Bb^b$). Therefore, the spheres $B_{12, 31}^a \cup (\partial B_{12, 31}^a \ast v)$ and $B_{12, 31}^b \cup (\partial B_{12, 31}^b \ast v)$ are both shellable.

In the rest of the section, we will establish the following result.
\begin{theorem}\label{thm:shellablespheres}
    Let $k \ge 1$. Suppose $v$ is a new vertex to $\cB^k$. Then the $3$-sphere $\cS^k \coloneq \cB^k \cup (\partial \cB^k\ast v)$ is shellable. 
\end{theorem}

We prove this by induction. We begin with the base case by directly providing a shelling. This shelling has a symmetry that helps simplify the induction later. Recall that $\comp{X}$ denotes the simplicial complex generated by $X$. 

\begin{example}[A shelling of $\cS^1$]\label{ex:shellingS1}
We use the notation from \cref{ex:25vert}. Recall that $\cB^1 = \bar{Q}_0 \cup \bar{Q}_1$, where $\bar{Q}_0 = \bar{Q}$, $\ \bar{Q}_1 = \phi_1(\bar{Q})$, and $\bar{Q}_0 \cap \bar{Q}_1 = A_0 = A_1 = A$. Therefore, 
\[
\partial \cB^1\ast v = \comp{(\partial Q_0 \ast v) \cup (\partial Q_1 \ast v)}.
\]
Each $\cF(\partial Q_i)$ contains the $11$ triangles that are on the boundary of $\bar{Q_i}$ but not in $A$. In particular, we can write $\cS^1$ as $B_0^1 \cup B_1^1$, where 
\begin{equation}\label{eq:halfsofS1}
    B^1_i = \comp{\bar{Q}_i \cup (\partial Q_i \ast v)}.
\end{equation}
Evidently, $B_1^1 = \phi_1(B_0^1)$. Below is a shelling of $B_0^1$. 
\begin{equation}\label{eq:shellingorderB0}
    \begin{array}{*{6}{l}}
    {\bf 4\ 8\ 9\ v}, &{\bf 5\ 8\ 9\ v}, &1\ 5\ 8\ 9, &1\ 4\ 8\ 9, &1\ 4\ 5\ 8, &{\bf 5\ 7\ 8\ v},\\
    4\ 5\ 7\ 8, &1\ 4\ 5\ 7, &{\bf 1\ 5\ 7\ v}, &{\bf 1\ 3\ 7\ v}, &1\ 3\ 4\ 7,\\
    2\ 4\ 9\ v, &1\ 2\ 4\ 9, &1\ 2\ 3\ 4,\\
    0\ 1\ 2\ 3, &\underline{0\ 1\ 3\ v}, &\underline{0\ 1\ 5\ v}, &0\ 1\ 2\ 5, &0\ 2\ 5\ 6, &\underline{0\ 5\ 6\ v},\\
    1\ 2\ 5\ 6, &1\ 2\ 6\ 9, &1\ 5\ 6\ 9, &\underline{5\ 6\ 9\ v}, & \underline{2\ 6\ 9\ v}.
    \end{array}
\end{equation}
This shelling is special because its reverse is also a shelling (which is always true for spheres, but not necessarily for balls). The reverse can be obtained by applying the automorphism $\tau= (0\ 7)(2\ 4)(6\ 8)$ to (\ref{eq:shellingorderB0}). Let $\Shell(B_0^1)$ and $\Srev(B_0^1)$ respectively denote the shelling in (\ref{eq:shellingorderB0}) and its reverse. Let $\Shell(B_1^1)$ and $\Srev(B_1^1)$ denote their image under $\phi_1$. We record $\Srev(B_1^1)$ here for future reference. 
\begin{equation}\label{eq:shellingorderB1}
    \begin{array}{*{6}{l}}
{\bf 2\ 6\ 9_1\ v}, &{\bf 5_1\ 6\ 9_1\ v}, &1_1\ 5_1\ 6\ 9_1, &1_1\ 2\ 6\ 9_1, &1_1\ 2\ 5_1\ 6, &{\bf 0\ 5_1\ 6\ v},\\
     0\ 2\ 5_1\ 6, &0\ 1_1\ 2\ 5_1, &{\bf 0\ 1_1\ 5_1\ v}, &{\bf 0\ 1_1\ 3\ v}, &0\ 1_1\ 2\ 3,\\
    1_1\ 2\ 3\ 4, &1_1\ 2\ 4\ 9_1, &2\ 4\ 9_1\ v,\\
    1_1\ 3\ 4\ 7, &\underline{1_1\ 3\ 7\ v}, &\underline{1_1\ 5_1\ 7\ v}, &1_1\ 4\ 5_1\ 7, &4\ 5_1\ 7\ 8, &\underline{5_1\ 7\ 8\ v}, 
    \\1_1\ 4\ 5_1\ 8, &1_1\ 4\ 8\ 9_1, &1_1\ 5_1\ 8\ 9_1, &\underline{5_1\ 8\ 9_1\ v}, &\underline{4\ 8\ 9_1\ v}.\\
\end{array}
\end{equation}
Together,
\begin{equation}\label{eq:shellingS1concat}
    \Shell(B_0^1), \quad \Srev(B_1^1)
\end{equation}
is a shelling of $\cS^1$. 
\end{example}

\begin{figure}[h]
    \centering
    \scalebox{1.2}{

\begin{tikzpicture}[line cap=round,
    line join=round,
    v/.style={circle, inner sep=0pt, outer sep=0pt},
    blk/.style={black, thick}
    ]

\newdimen\R
\R=40pt

\foreach \x/\c in
    {-80/1,
     80/2,
     120/3,
     180/4,
     240/5,
     300/6,
     0/7%
    }
     \node[v](\c) at (\x:\R) {};

\node[circle,fill=black, inner sep=2pt] (vert) at (2,2) {};
\path[fill=T-Q-B0, draw=none]
        (1.center) -- (2.center) -- (vert.center)-- cycle;

\node[circle, fill=black, inner sep=2pt, label=above:$v$] (vert) at (2,2) {};
\draw[blk] (0,0) circle (\R);
\draw[blk, dashed](1)--(vert);
\draw[blk, dashed](2)--(vert);
\draw[blk](3)--(vert);
\draw[blk](4)--(vert);
\draw[blk](5)--(vert);
\draw[blk](6)--(vert);
\draw[blk](7)--(vert);
\draw [black,line width=3pt] (1)--(2);
\node at (-0.1, 0){$A_J$};
\node at (1, -0.5){$\bar{Q}_{J}$};
\node at (0.8, 0.8){$A_J \ast v$};
\end{tikzpicture}
}
    \caption{A diagram showing the replacement of $A_J \ast v$ (the shaded area) with $\comp{\bar{Q}_{J} \cup (\partial Q_J \ast v)}$. The left half of the disk represents the existing ball, and the right half of the disk represents the new attachment $\bar{Q}_{J}$. Their intersection $A_J$ is represented by the thick line dividing the disk. The cycle consisting of the thick line and two dashed lines represents the sphere $A_J \cup (\partial A_J \ast v)$.}
    \label{fig:cone}
\end{figure}
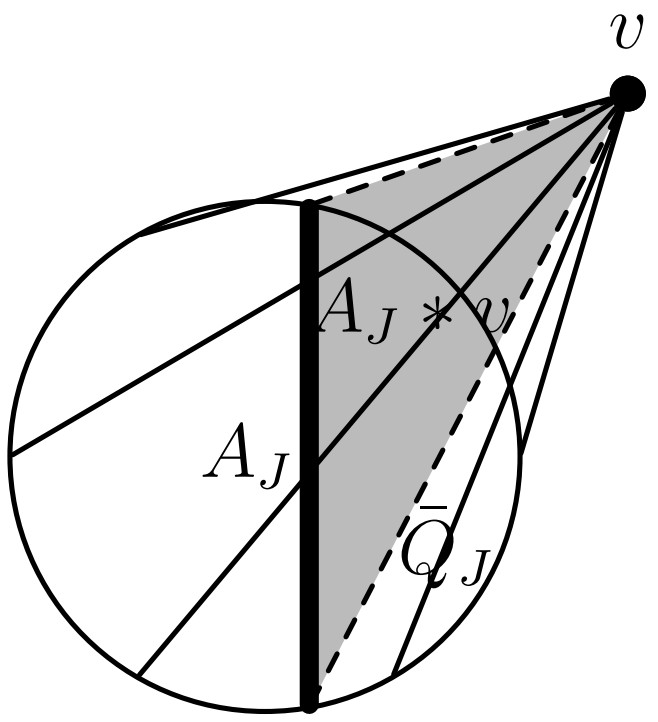

The key idea of the proof of \cref{thm:shellablespheres} is as follows. For $k \ge 2$, we build a shelling of $\cS^k$ from the shelling of $\cS^{k-1}$ constructed in the last step, with the base case given by (\ref{eq:shellingS1concat}). Recall that we can build $\cB^k$ from $\cB^{k-1}$ by gluing new balls $\{\bar{Q}_{J}\}_{J \in \{0, 1\}^k}$ one by one. Therefore, what happens to the coned sphere is we replace the ball $A_J \ast v$ with the ball $\comp{\bar{Q}_{J} \cup (\partial Q_J \ast v)}$. Notice that the latter is a copy of (\ref{eq:halfsofS1}). On the facet level, we are replacing 
\begin{equation}\label{eq:oldfacets}
    \cF(A_J \ast v) = \{T \cup v: T \in \cF(A_J)\}
\end{equation}
with
\begin{equation}\label{eq:newfacets}
    \cF(\bar{Q}_{J}) \cup \{T \cup v: T \in \cF(\partial Q_J)\}.
\end{equation}
Moreover, the intersection of the new ball and old ball is
\begin{equation*}
    (A_J \ast v) \cap \comp{\bar{Q}_{J} \cup (\partial Q_J \ast v)} = A_J \cup (\partial A_J \ast v).
\end{equation*}
See \cref{fig:cone} for an illustration of the replacement.

For readability, we explain the inductive step from $\cS^1$ to $\cS^2$ instead of going through the general step. The argument for the general step is completely analogous. 

\begin{example}[Extending the shelling of $\cS^1$ in \cref{ex:shellingS1} to a shelling of $\cS^2$]\label{ex:shellingS2}
Glue $\bar{Q}_{00}$ to $\cB^1$ as described in \cref{def:bk}. The facets in $\cF(A_{00} \ast v)$ are highlighted in boldface in (\ref{eq:shellingorderB0}). In the formal labeling of $\bar{Q}_{00}$, this is 
    \begin{equation}\label{eq:segments}
        0_{00}\ 2_{00}\ 6_{00}\ v,\ 0_{00}\ 2_{00}\ 3_{00}\ v,\ \dots,\ 2_{00}\ 3_{00}\ 4_{00}\ v,\ \dots,\ 3_{00}\ 4_{00}\ 7_{00}\ v, \ 4_{00}\ 7_{00}\ 8_{00}\ v, \ \dots.
    \end{equation}
Let $s_1$, $s_2$, $s_3$ respectively denote the three segments in (\ref{eq:segments}), and $m_i$ denote the segment of $\Shell(B_0^1),\ \Srev(B_1^1)$ (\ref{eq:shellingorderB0}) between $s_i$ and $s_{i+1}$ for $i \in [3]$. Thus 
\[
\Shell(B_0^1),\ \Srev(B_1^1) = s_1, m_1,s_2,m_2,s_3,m_3.
\]
We replace $s_1$, $s_2$, $s_3$ with sequences of facets in $\cF(\bar{Q}_{00}) \cup \{T \cup v: \cF(\partial Q_{00})\}$ according to the following rules:
\begin{equation}\label{00replacementrules}
\begin{array}{*{6}{l}}
0_{00}\ 2_{00}\ 6_{00}\ v, &\to &\underline{2_{00}\ 6_{00}}\  9_{00}\  \underline{v}, & 5_{00}\  \underline{6_{00}}\  9_{00}\  \underline{v}, & 1_{00}\  5_{00}\  \underline{6_{00}}\  9_{00}, & 1_{00}\  \underline{2_{00}\ 6_{00}}\  9_{00},\\ 

0_{00}\ 2_{00}\ 3_{00}\ v, &&1_{00}\  \underline{2_{00}}\  5_{00}\  \underline{6_{00}}, & \underline{0_{00}}\  5_{00}\  \underline{6_{00}\ v}, & \underline{0_{00}\ 2_{00}}\  5_{00}\  \underline{6_{00}}, & \underline{0_{00}}\  1_{00}\  \underline{2_{00}}\  5_{00},\\

&&\underline{0_{00}}\  1_{00}\  5_{00}\  \underline{v}, & \underline{0_{00}}\  1_{00}\  \underline{3_{00}\ v}, & \underline{0_{00}}\  1_{00}\  \underline{2_{00}\ 3_{00}},&\\

&&&&&\\
2_{00}\ 3_{00}\ 4_{00}\ v &\to & 1_{00}\  \underline{2_{00}\ 3_{00}\ 4_{00}}, & 1_{00}\  \underline{2_{00}\ 4_{00}}\  9_{00}, & \underline{2_{00}\ 4_{00}}\  9_{00}\  \underline{v},&\\

&&&&&\\
3_{00}\ 4_{00}\ 7_{00}\ v, &\to &
1_{00}\  \underline{3_{00}\ 4_{00}\ 7_{00}}, & 1_{00}\  \underline{3_{00}\ 7_{00}\ v}, & 1_{00}\  5_{00}\  \underline{7_{00}\ v}, & 1_{00}\  \underline{4_{00}}\  5_{00}\  \underline{7_{00}}, \\

4_{00}\ 7_{00}\ 8_{00}\ v,&&\underline{4_{00}}\  5_{00}\  \underline{7_{00}\ 8_{00}}, & 5_{00}\  \underline{7_{00}\ 8_{00}\ v}, & 1_{00}\  \underline{4_{00}}\  5_{00}\  \underline{8_{00}}, & 1_{00}\  \underline{4_{00}\ 8_{00}}\  9_{00}, \\
    
&&1_{00}\  5_{00}\  \underline{8_{00}}\  9_{00}, & 5_{00}\  \underline{8_{00}}\  9_{00}\  \underline{v}, & \underline{4_{00}\ 8_{00}}\  9_{00}\  \underline{v}. &\\
\end{array}
\end{equation}





    

Let $s_i'$ denote the replacement for $s_i$ for each $i$. Check that $s_1', s_2', s_3'$ is itself a shelling (in this case, it is the reverse of (\ref{eq:shellingorderB0})). In \cref{prop:shellingQ00}, we will show that 
\begin{equation}\label{eq:shellingconcatQ00}
    s_1', m_1,s_2',m_2,s_3',m_3
\end{equation}
is a shelling of $(\cB^1 \cup \bar{Q}_{00}) \cup (\partial (\cB^1 \cup \bar{Q}_{00}) \ast v)$. 

Next, we glue $\bar{Q}_{11}$. The facets in $\cF(A_{11} \ast v)$ are highlighted in boldface in (\ref{eq:shellingorderB1}). In the formal labeling of $\bar{Q}_{11}$, this is 
    \begin{equation*}
        0_{11}\ 2_{11}\ 6_{11}\ v,\ 0_{11}\ 2_{11}\ 3_{11}\ v,\ \dots,\ 2_{11}\ 3_{11}\ 4_{11}\ v,\ \dots,\ 3_{11}\ 4_{11}\ 7_{11}\ v, \ 4_{11}\ 7_{11}\ 8_{11}\ v, \ \dots.
    \end{equation*}
Define a different set of replacement rules:
\begin{equation}\label{11replacementrules}
\begin{array}{*{6}{l}}
0_{11}\ 2_{11}\ 6_{11}\ v, &\to &2_{11}\  6_{11}\  9_{11}\  v, & 5_{11}\  6_{11}\  9_{11}\  v, & 1_{11}\  5_{11}\  6_{11}\  9_{11}, & 1_{11}\  2_{11}\  6_{11}\  9_{11},\\ 

0_{11}\ 2_{11}\ 3_{11}\ v, &&1_{11}\  2_{11}\  5_{11}\  6_{11}, & 0_{11}\  5_{11}\  6_{11}\  v, & 0_{11}\  2_{11}\  5_{11}\  6_{11}, & 0_{11}\  1_{11}\  2_{11}\  5_{11},\\

&&0_{11}\  1_{11}\  5_{11}\  v, & 0_{11}\  1_{11}\  3_{11}\  v, & 0_{11}\  1_{11}\  2_{11}\  3_{11},&\\

&&&&&\\
2_{11}\ 3_{11}\ 4_{11}\ v &\to & 2_{11}\  4_{11}\  9_{11}\  v, & 1_{11}\  2_{11}\  4_{11}\  9_{11}, & 1_{11}\  2_{11}\  3_{11}\  4_{11},&\\

&&&&&\\
3_{11}\ 4_{11}\ 7_{11}\ v, &\to &
1_{11}\  3_{11}\  4_{11}\  7_{11}, & 4_{11}\  8_{11}\  9_{11}\  v, & 5_{11}\  8_{11}\  9_{11}\  v, & 1_{11}\  5_{11}\  8_{11}\  9_{11}, \\

&&1_{11}\ 4_{11}\ 8_{11}\ 9_{11}, &1_{11}\ 4_{11}\ 5_{11}\ 8_{11}, & 1_{11}\  4_{11}\  5_{11}\  7_{11}, & 4_{11}\  5_{11}\  7_{11}\  8_{11},\\

&& 5_{11}\  7_{11}\  8_{11}\  v,  & 1_{11}\  5_{11}\  7_{11}\  v, & 1_{11}\  3_{11}\  7_{11}\  v.\\
\end{array}
\end{equation}
Additionally, apply the left-right symmetry $\phi_5\phi_4^{-1}\phi_3\phi_2^{-1}\tau$ to (\ref{00replacementrules}) and (\ref{11replacementrules}) to respectively obtain the replacement rules for $\bar{Q}_{01}$ and $\bar{Q}_{10}$. The facets in $\cF(A_{01} \ast v)$ and $\cF(A_{10} \ast v)$ are respectively underlined in (\ref{eq:shellingorderB0}) and (\ref{eq:shellingorderB1}). Since the replaced segments do not interfere with each other, we can use an analogous argument to the proof of \cref{prop:shellingQ00} and conclude that the replacements result in a shelling for $\cS^2$. 

Furthermore, by construction, for every $J \in \{00, 01, 10, 11\}$, we have in the shelling either
\[
1_J\ 3_J\ 7_J\ v,\ 1_J\ 5_J\ 7_J\ v,\ \dots,\ 5_J\ 7_J\ 8_J\ v,\ \dots,\ 5_J\ 8_J\ 9_J\ v, \ 4_J\ 8_J\ 9_J\ v, \ \dots.
\]
or its reverse, and either
\[
2_J\ 6_J\ 9_J\ v,\ 5_J\ 6_J\ 9_J\ v,\ \dots,\ 0_J\ 5_J\ 6_J\ v,\ \dots,\ 0_J\ 1_J\ 5_J\ v, \ 0_J\ 1_J\ 3_J\ v, \ \dots.
\]
or its reverse. These respectively correspond to the facets in $\cF(A_{J0} \ast v)$ and $\cF(A_{J1} \ast v)$. This allows us to repeat the construction for the next $k$. 
\end{example}

\begin{proposition}\label{prop:shellingQ00}
    The sequence $s_1', m_1,s_2',m_2,s_3',m_3$ (\ref{eq:shellingconcatQ00}) in \cref{ex:shellingS2} is a shelling of $(\cB^1 \cup \bar{Q}_{00}) \cup (\partial (\cB^1 \cup \bar{Q}_{00}) \ast v)$.
\end{proposition}
\begin{proof}
Let $\prec$ denote the order defined by this sequence. Recall that both the new and the old balls intersect the rest of the sphere at $A_{00} \cup (\partial A_{00} \ast v)$. Moreover, observe that the new ball intersects $A_{00} \cup (\partial A_{00} \ast v)$ at every face without the vertices $1_{00}, 5_{00}, 9_{00}$, which are the new vertices introduced by $\bar{Q}_{00}$. Therefore, 
\begin{equation}\label{eq:newoldintersection}
    \begin{aligned}
    \comp{s_1} \cap (A_{00} \cup (\partial A_{00} \ast v)) &= \comp{s_1'} \cap (A_{00} \cup (\partial A_{00} \ast v))\\
    &= \comp{2_{00}\ 6_{00}\ v,\ 0_{00}\ 6_{00}\ v,\ 0_{00}\ 2_{00}\ 6_{00},\ 0_{00}\ 3_{00}\ v,\ 0_{00}\ 2_{00}\ 3_{00}}.\\
    \comp{s_3} \cap (A_{00} \cup (\partial A_{00} \ast v)) &= \comp{s_3'} \cap (A_{00} \cup (\partial A_{00} \ast v))\\
    &= \comp{3_{00}\ 4_{00}\ 7_{00},\ 3_{00}\ 7_{00}\ v,\ 4_{00}\ 7_{00}\ 8_{00},\ 7_{00}\ 8_{00}\ v,\ 4_{00}\ 8_{00}\ v}.\\
    \comp{s_2} \cap (A_{00} \cup (\partial A_{00} \ast v)) &= \comp{2_{00}\ 3_{00}\ 4_{00},\ 2_{00}\ 4_{00}\ v,\ 3_{00}\ v}.\\
    \comp{s_2'} \cap (A_{00} \cup (\partial A_{00} \ast v)) &= \comp{2_{00}\ 3_{00}\ 4_{00},\ 2_{00}\ 4_{00}\ v}.
\end{aligned}
\end{equation}
For easy reference, the faces of these intersections are underlined in $s_1' \cup s_2' \cup s_3'$ in (\ref{00replacementrules}). By examining these faces and the pairwise intersections between the facets in $s_1' \cup s_2' \cup s_3'$, we can conclude that
\begin{claim}\label{clm:shellingS2}
Let $F$ and $F'$ be facets of $(\cB^1 \cup \bar{Q}_{00}) \cup (\partial (\cB^1 \cup \bar{Q}_{00}) \ast v)$ such that $F' \prec F$.
\begin{enumerate}
\item Suppose there is an old facet $T' \in s_i$ such that $|F \cap T'| = 3$ and $F \cap T' \in A_{00} \cup (\partial A_{00} \ast v)$, then there exists an $F'' \in s_i'$ such that $F \cap F'' = F \cap T'$. 
\item Suppose $F \in s_1' \cup s_2' \cup s_3'$ and $F \cap F' \in \comp{s_1' \cup s_2' \cup s_3'} \cap (A_{00} \cup (\partial A_{00} \ast v))$, then there exists an $F'' \in s_1' \cup s_2' \cup s_3'$ such that $F'' \prec F$, $\ |F \cap F''| = 3$ and $F \cap F' \subseteq F \cap F''$.
\end{enumerate}
\end{claim}
Let $F$ and $F'$ be facets of $(\cB^1 \cup \bar{Q}_{00}) \cup (\partial (\cB^1 \cup \bar{Q}_{00}) \ast v)$ such that $F' \prec F$. By an equivalent definition of shellability, it suffices to show that for every pair of facets $F$ and $F'$ such that $F' \prec F$, there exists a facet $F'' \prec F$ such that $|F \cap F''| = 3$ and $F \cap F' \subseteq F \cap F''$.

{\bf Case 1.} Suppose $F \in m_1 \cup m_2 \cup m_3$. The idea is that $F$ intersects $s_i$ and $s_i'$ the same way. 
\begin{itemize}
    \item If $F' \in s_i'$ for some $i$, then $F \cap F' \in A_{00} \cup (\partial A_{00} \ast v)$. By (\ref{eq:newoldintersection}), there is an old facet $T \in s_i$ such that $F \cap F' \subseteq F \cap T$. 
    
    We now work in the old shelling $\Shell(B_0^1),\ \Srev(B_1^1)$. There exists a $T' \in \Shell(B_0^1),\ \Srev(B_1^1)$ preceding $F$ such that $|F \cap T'| = 3$ and $F \cap T \subseteq F \cap T'$. 

    If $T' \in s_j$ for some $j$, then by \cref{clm:shellingS2}(1), there exists an $F'' \in s_j'$ such that $F \cap F'' = F \cap T'$, so 
    \[
    F \cap F' \subseteq F \cap T \subseteq F \cap T' = F \cap F''.
    \]
    Moreover, since we have replaced $s_j$ with $s_j'$ as a whole and $F \notin s_j'$, every facet in $s_j'$ precedes $F$. In particular, $F'' \prec F$. 

    If $T' \in m_1 \cup m_2 \cup m_3$, then take $F'' = T'$ and we are done.
    
    \item If $F' \in m_1 \cup m_2 \cup m_3$, then we again work in the old shelling $\Shell(B_0^1),\ \Srev(B_1^1)$. Repeat the argument above to find $F''$.
\end{itemize}

{\bf Case 2.} Suppose $F \in s_1' \cup s_2' \cup s_3'$. If $F \cap F' \in \comp{s_1' \cup s_2' \cup s_3'} \cap (A_{00} \cup (\partial A_{00} \ast v))$, then by \cref{clm:shellingS2}(2), there exists a qualifying $F''$. Otherwise, $F \cap F'$ is a new face of the new ball. Since $s_1', s_2', s_3'$ itself is a shelling, it must be covered by triangle $F \cap F''$ for some $F'' \in s_1' \cup s_2' \cup s_3'$ such that $F'' \prec F$. 
\end{proof}
\section{The partitionability conjecture in dimension two}\label{sec:2dpartition}


In this section, we prove the Partitionability Conjecture for $2$-dimensional simplicial complexes. Let $\bbk$ be a field. For a graph $G$, let $Z(G, \bbk)$ denote the cycle space of $G$ over $\bbk$. For a simplicial complex $\Delta$, let $\widetilde H_i(\Delta; \bbk)$ denote the reduced $i$-th simplicial homology group of $\Delta$ over $\bbk$. Recall the following topological definition for Cohen--Macaulay complexes:
\begin{theorem}\label{thm:reisner}\cite[Theorem 1]{MR407036} A simplicial complex $\Delta$ is Cohen--Macaulay over $\bbk$ if and only if for all $\sigma \in \Delta$ and all $i < \dim \lk_{\Delta} \sigma$, we have $\widetilde H_i(\lk_{\Delta} \sigma; \bbk) = 0$. 
\end{theorem}
Let $\Delta_{(1)}$ denote the $1$-skeleton of $\Delta$. For a face $F \in \Delta$, let $\partial F \coloneq 2^F \setminus \{F\}$, the boundary of the simplex generated by $F$. We obtain the following observation.
\begin{proposition}\label{prop:cyclespace}
    Suppose $\Delta$ is a $2$-dimensional simplicial complex that is Cohen--Macaulay over $\bbk$, then $Z(\Delta_{(1)}; \bbk) = \Span_{\bbk}\{\partial F: F \in \cF(\Delta)\}$. 
\end{proposition}
\begin{proof}
    By \cref{thm:reisner}, $\widetilde H_1(\Delta; \bbk) = 0$. Meanwhile, $\widetilde{H}_1(\Delta; \bbk) = Z_1(\Delta; \bbk)/B_1(\Delta; \bbk)$, where $Z_1(\Delta; \bbk)$ and $B_1(\Delta; \bbk)$ are respectively the spaces of $1$-cycles and $1$-boundaries of $\Delta$. By definition, $Z_1(\Delta; \bbk) = Z(\Delta_{(1)}; \bbk)$ and $B_1(\Delta; \bbk) = \Span_{\bbk}\{\partial F: F \in \cF(\Delta)\}$.
\end{proof}
A $d$-dimensional simplicial complex $\Delta$ is \emph{strongly connected} if given any two facets $F, F'$ of $\Delta$, there exists a sequence of facets $F_1, \dots, F_n$ such that $F_1 = F$, $F_n = F'$ and $|F_i \cap F_{i + 1}| = d$ for $i \in [n-1]$. We recall the following useful consequence of Cohen--Macaulayness.
\begin{proposition}\label{prop:strongconnect}\cite[Proposition 11.7]{MR1373690}
    Every Cohen--Macaulay simplicial complex is strongly connected.
\end{proposition}

We are now ready to prove \cref{thm:2dpartitionability}. 
\thmB*
\begin{proof}
    We will inductively construct a partitioning $\Delta = \bigsqcup_{F \in \cF(\Delta)}I_F$ satisfying the conditions (P1)-(P3) below. 
    
    Let $G$ denote the $1$-skeleton of $\Delta$. After the $i$-th step of the construction, let $G_i$ denote the set of all faces of $G$ matched in the partitioning so far, and $\cF_i$ denote the set of unmatched facets. Our goal is to show that, for every $i$, 
    \begin{enumerate}
        \item[(P1)] $G_i$ is a subgraph of $G$. In particular, if an edge of $\Delta$ is in $G_i$, then so are its endpoints.
        \item[(P2)] $G_i$ is connected.
        \item[(P3)] $Z(G; \bbk) = Z(G_i; \bbk) + \Span_{\bbk}\{\partial F: F \in \cF_i\}$ (where the orientations of the edges are inherited through $G_i \subseteq G \subseteq \Delta$). 
    \end{enumerate}

    For the first step, let $F_1$ be an arbitrary facet of $\Delta$ and let $I_{F_1} = [\emptyset, F_1]$. Then (P1) and (P2) are immediately satisfied as $G_1 = \partial F_1$. Moreover,
    \[
    Z(\partial F_1; \bbk) + \Span_{\bbk}\{\partial F: F \in \cF(\Delta) \setminus \{F_1\}\} = \Span_{\bbk}\{\partial F: F \in \cF(\Delta)\}, 
    \]
    which is exactly $Z(G; \bbk)$ by \cref{prop:cyclespace}.

    Now, suppose conditions (P1)-(P3) are satisfied after the $i$-th step and $\cF_i \ne \emptyset$. We first prove the following claim.

    \claimsfor{B}
    \begin{claim}\label{clm:matchededge}
        There exists a facet in $\cF_i$ with an edge already matched.
    \end{claim}
    \begin{proof}[Proof of \cref{clm:matchededge}]
        Suppose otherwise for contradiction. Since $\Delta$ is strongly connected by \cref{prop:strongconnect}, there exists a facet $F'$ with both matched and unmatched edges (for example, we can find a sequence of adjacent facets from $F_1$ to any facet in $\cF_i$, and choose the first facet that has unmatched edges). By (P3), $\partial F'$ is a linear combination of some $z \in Z(G_i; \bbk)$ and $\{\partial F: F \in \cF_i\}$. Since every $F \in \cF_i$ contains only unmatched edges, $z$ must contain exactly the matched edges of $\partial F'$. But a proper subset of $\partial F'$ cannot be a cycle, a contradiction.
    \end{proof}

    Let $F_{i+1} = abc \in \cF_i$ such that $ab \in G_i$. Then (P1) implies $a, b \in G_i$. \cref{ex:dunce} illustrates {\bf Case~2} and the most complicated {\bf Case~3} below.

    {\bf Case 1.} $\partial F_{i+1} \subseteq G_i$. Then let $I_{abc} = [abc, abc]$. (P1)-(P3) follow immediately.
    
    {\bf Case 2.} $c \notin G_i$. Then let $I_{abc} = [c, abc]$. (P1)-(P3) follow immediately.
    
    {\bf Case 3.} $c \in G_i$, but at least one of $ac, bc$ is unmatched. Let 
    \[
    W\coloneq Z(G_i; \bbk) + \Span_{\bbk}\{\partial F: F \in \cF_i \setminus \{F_{i+1}\}\},
    \]
    so that $Z(G; \bbk) = W + \Span_{\bbk}\{\partial F_{i+1}\}$. 
    
    Suppose first that $W = Z(G; \bbk)$. Then choose any unmatched edge $e$ of $F_{i+1}$ and let $I_{F_{i+1}} = [e, F_{i+1}]$. In this case, $G_{i+1} = G_i \sqcup \{e\}$, satisfying (P1) (P2), and $Z(G_{i+1}; \bbk) + \Span_{\bbk}\{\partial F: F \in \cF_{i+1}\} = W = Z(G; \bbk)$. 
    
    Now suppose $W \ne Z(G; \bbk)$. Then $\partial F_{i+1} \notin W$ and $W$ has codimension $1$ in $Z(G; \bbk)$. For each unmatched edge $e$ of $F_{i+1}$, let $p_e$ be a path in $G_i$ such that $z_e \coloneq p_e \sqcup \{e\}$ is a cycle. This is possible since the endpoints of $e$ are in $G_i$ and by (P2) $G_i$ is connected. The idea is that we can find a cycle $z$ in $Z(G_i; \bbk)$ as a linear combination of $\{z_e: e \text{ is an unmatched edge of } F_{i+1}\}$ and $\partial F_{i+1}$ by cancelling out the edges $e$. But since $\partial F_{i+1} \notin W$, at least one of $z_e$ is not in $W$. We choose the corresponding $e$ and assign $I_{F_{i+1}} = [e, F_{i+1}]$. The detailed construction of $z$ is worked out as follows.
    
    Assume $z_e$ is oriented in a way that $z_e = p_e + e$. Assume $\partial F_{i+1} = ab + bc - ac$ and let $\epsilon_e$ denote the coefficient for the edge $e$ in $\partial F_{i+1}$. If both $ac, bc$ are unmatched, then
    \[
    z = \partial F_{i+1} - \sum_{e \text{ unmatched}} \epsilon_e z_e = ab + bc - ac - (p_{bc} + bc - p_{ac} - ac) = ab - p_{bc} + p_{ac}. 
    \]
    If only one of $ac, bc$ are unmatched, say $ac$, then
    \[
    z = \partial F_{i+1} - \sum_{e \text{ unmatched}} \epsilon_e z_e = ab + bc - ac - (- p_{ac} - ac) = ab + bc + p_{ac}. 
    \]
    In either case, $z \in Z(G_i; \bbk)$. Now, $G_{i+1} = G_i \sqcup \{e\}$ where $z_e \notin W$. Since $W$ has codimension $1$ in $Z(G; \bbk)$, 
    \[
    Z(G_{i+1}; \bbk) + \Span_{\bbk}\{\partial F: F \in \cF_{i+1}\} = W + \bbk z_e = Z(G; \bbk). 
    \]
    This completes the induction. After the last step, say $m$-th, $\cF_m = \emptyset$ and $Z(G; \bbk) = Z(G_m; \bbk)$. Since $\Delta$ is pure, every edge $e \in G$ is contained in some facet $F$. The cycle $\partial F$ is in $Z(G_m; \bbk)$ with a nonzero coefficient for $e$. Therefore, $e \in G_m$ and we conclude that $G = G_m$. All faces are matched to facets and the interval at every step is new, so this process yields a partitioning of $\Delta$.
\end{proof}

\begin{example}\label{ex:dunce}
Take $\Delta$ to be the $8$-vertex triangulation of the dunce hat shown in \cref{fig:dunce}. We demonstrate the first four steps to construct a partitioning of $\Delta$ according to the algorithm in the proof of \cref{thm:2dpartitionability}.
    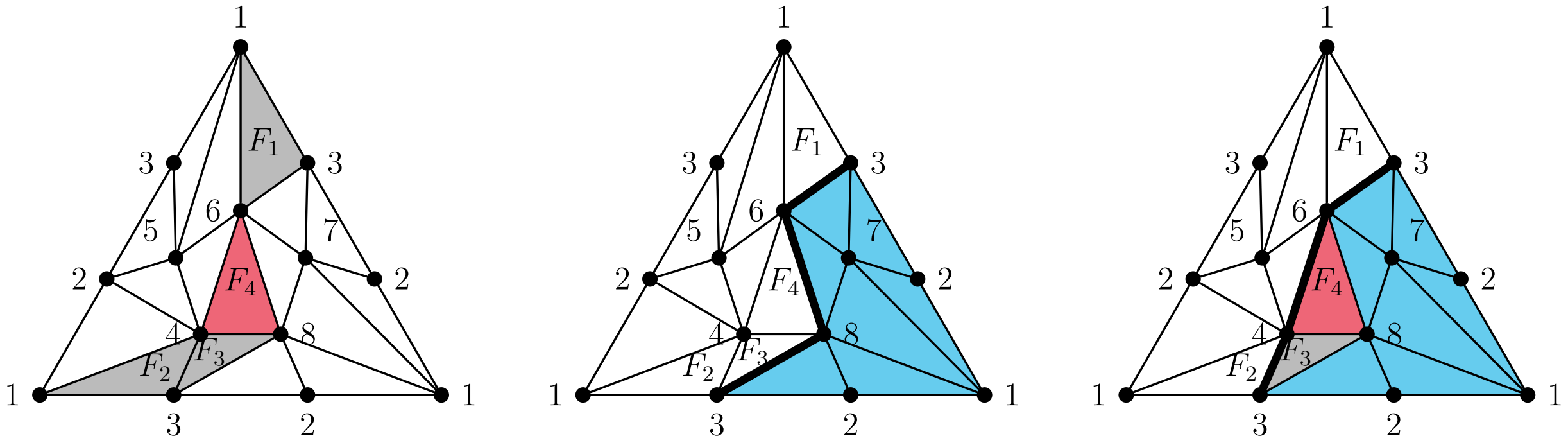
\begin{figure}[h]
        \centering
        \scalebox{0.8}{
\begin{tikzpicture}[line cap=round,
    line join=round,
    v/.style={circle,fill=black, inner sep=2pt},
    blk/.style={black, thick}
    ]

\begin{scope}[shift={(0,0)}]
\newdimen\R
\R=85pt
\newdimen\r
\r=25pt

\foreach \x/\l/\p/\c in
    {90/{$1$}/above/top1,
     210/{$1$}/left/left1,
     330/{$1$}/right/right1%
    }
     \node[v, label={\p:\l}] (\c) at (\x:\R) {};

\foreach \x/\l/\p/\c in
    {90/{$6$}/left/v6,
     162/{$5$}/above left/v5,
     234/{$4$}/left/v4,
     306/{$8$}/right/v8,
     378/{$7$}/above right/v7%
    }
     \node[v, label={\p:\l}] (\c) at (\x:\r) {};

\foreach \x/\l/\p/\c in
    {0/{$2$}/right/right2,
     60/{$3$}/right/right3,
     120/{$3$}/left/left3,
     180/{$2$}/left/left2,
     240/{$3$}/below/bot3,
     300/{$2$}/below/bot2%
    }
     \node[v, label={\p:\l}] (\c) at (\x:{\R/sqrt(3)}) {};

\draw[blk] (90:\R) \foreach \x in {210,330,90} {  -- (\x:\R) };
\draw[blk] (90:\r) \foreach \x in {162,234,306,378,90} {  -- (\x:\r) };

\draw[blk] (top1) -- (v5);
\draw[blk] (top1) -- (v6);
\draw[blk] (left1) -- (v4);
\draw[blk] (right1) -- (v8);
\draw[blk] (right1) -- (v7);
\draw[blk] (v6) -- (v8);
\draw[blk] (v6) -- (v4);
\draw[blk] (left3) -- (v5);
\draw[blk] (left2) -- (v5);
\draw[blk] (left2) -- (v4);
\draw[blk] (right3) -- (v6);
\draw[blk] (right3) -- (v7);
\draw[blk] (right2) -- (v7);
\draw[blk] (bot3) -- (v4);
\draw[blk] (bot3) -- (v8);
\draw[blk] (bot2) -- (v8);

\node[label={$F_1$}] (F1) at (0.3,1.3) {};
\node[label={$F_2$}] (F2) at (-1.1,-1.6) {};
\node[label={$F_3$}] (F3) at (-0.4,-1.4) {};
\node[label={$F_4$}] (F4) at (0,-0.5) {};

\begin{scope}[on background layer]
    \path[fill=T-Q-B0, draw=none]
        (top1.center) -- (right3.center) -- (v6.center) -- cycle;
        
    \path[fill=T-Q-B0, draw=none]
        (left1.center) -- (bot3.center) -- (v4.center) -- cycle;

    \path[fill=T-Q-B0, draw=none]
        (v4.center) -- (bot3.center) -- (v8.center) -- cycle;

    \path[fill=T-Q-B5, draw=none]
        (v4.center) -- (v6.center) -- (v8.center) -- cycle;
\end{scope}
\end{scope}

\begin{scope}[shift={(7,0)}]
\newdimen\R
\R=85pt
\newdimen\r
\r=25pt

\foreach \x/\l/\p/\c in
    {90/{$1$}/above/top1,
     210/{$1$}/left/left1,
     330/{$1$}/right/right1%
    }
     \node[v, label={\p:\l}] (\c) at (\x:\R) {};

\foreach \x/\l/\p/\c in
    {90/{$6$}/left/v6,
     162/{$5$}/above left/v5,
     234/{$4$}/left/v4,
     306/{$8$}/right/v8,
     378/{$7$}/above right/v7%
    }
     \node[v, label={\p:\l}] (\c) at (\x:\r) {};

\foreach \x/\l/\p/\c in
    {0/{$2$}/right/right2,
     60/{$3$}/right/right3,
     120/{$3$}/left/left3,
     180/{$2$}/left/left2,
     240/{$3$}/below/bot3,
     300/{$2$}/below/bot2%
    }
     \node[v, label={\p:\l}] (\c) at (\x:{\R/sqrt(3)}) {};

\draw[blk] (90:\R) \foreach \x in {210,330,90} {  -- (\x:\R) };
\draw[blk] (90:\r) \foreach \x in {162,234,306,378,90} {  -- (\x:\r) };

\draw[blk] (top1) -- (v5);
\draw[blk] (top1) -- (v6);
\draw[blk] (left1) -- (v4);
\draw[blk] (right1) -- (v8);
\draw[blk] (right1) -- (v7);
\draw[black, line width=3pt] (v6) -- (v8);
\draw[blk] (v6) -- (v4);
\draw[blk] (left3) -- (v5);
\draw[blk] (left2) -- (v5);
\draw[blk] (left2) -- (v4);
\draw[black, line width=3pt] (right3) -- (v6);
\draw[blk] (right3) -- (v7);
\draw[blk] (right2) -- (v7);
\draw[blk] (bot3) -- (v4);
\draw[black, line width=3pt] (bot3) -- (v8);
\draw[blk] (bot2) -- (v8);

\node[label={$F_1$}] (F1) at (0.3,1.3) {};
\node[label={$F_2$}] (F2) at (-1.1,-1.6) {};
\node[label={$F_3$}] (F3) at (-0.4,-1.4) {};
\node[label={$F_4$}] (F4) at (0,-0.5) {};

\begin{scope}[on background layer]
    \path[fill=T-Q-B2, draw=none]
        (right3.center) -- (right1.center) -- (bot3.center) 
        -- (v8.center) -- (v6.center) -- cycle;
\end{scope}
\end{scope}

\begin{scope}[shift={(14,0)}]
\newdimen\R
\R=85pt
\newdimen\r
\r=25pt

\foreach \x/\l/\p/\c in
    {90/{$1$}/above/top1,
     210/{$1$}/left/left1,
     330/{$1$}/right/right1%
    }
     \node[v, label={\p:\l}] (\c) at (\x:\R) {};

\foreach \x/\l/\p/\c in
    {90/{$6$}/left/v6,
     162/{$5$}/above left/v5,
     234/{$4$}/left/v4,
     306/{$8$}/right/v8,
     378/{$7$}/above right/v7%
    }
     \node[v, label={\p:\l}] (\c) at (\x:\r) {};

\foreach \x/\l/\p/\c in
    {0/{$2$}/right/right2,
     60/{$3$}/right/right3,
     120/{$3$}/left/left3,
     180/{$2$}/left/left2,
     240/{$3$}/below/bot3,
     300/{$2$}/below/bot2%
    }
     \node[v, label={\p:\l}] (\c) at (\x:{\R/sqrt(3)}) {};

\draw[blk] (90:\R) \foreach \x in {210,330,90} {  -- (\x:\R) };
\draw[blk] (90:\r) \foreach \x in {162,234,306,378,90} {  -- (\x:\r) };

\draw[blk] (top1) -- (v5);
\draw[blk] (top1) -- (v6);
\draw[blk] (left1) -- (v4);
\draw[blk] (right1) -- (v8);
\draw[blk] (right1) -- (v7);
\draw[blk] (v6) -- (v8);
\draw[black, line width=3pt] (v6) -- (v4);
\draw[blk] (left3) -- (v5);
\draw[blk] (left2) -- (v5);
\draw[blk] (left2) -- (v4);
\draw[black, line width=3pt] (right3) -- (v6);
\draw[blk] (right3) -- (v7);
\draw[blk] (right2) -- (v7);
\draw[black, line width=3pt] (bot3) -- (v4);
\draw[blk] (bot3) -- (v8);
\draw[blk] (bot2) -- (v8);

\node[label={$F_1$}] (F1) at (0.3,1.3) {};
\node[label={$F_2$}] (F2) at (-1.1,-1.6) {};
\node[label={$F_3$}] (F3) at (-0.4,-1.4) {};
\node[label={$F_4$}] (F4) at (0,-0.5) {};

\begin{scope}[on background layer]
    \path[fill=T-Q-B2, draw=none]
        (right3.center) -- (right1.center) -- (bot3.center) -- (v8.center) -- (v6.center) -- cycle;
        
    \path[fill=T-Q-B5, draw=none]
        (v4.center) -- (v6.center) -- (v8.center) -- cycle;

        \path[fill=T-Q-B0, draw=none]
        (v4.center) -- (bot3.center) -- (v8.center) -- cycle;
\end{scope}
\end{scope}
\end{tikzpicture}
}
        \caption{The first four steps to construct a partitioning of an $8$-vertex triangulation of the dunce hat according to the algorithm in the proof of \cref{thm:2dpartitionability}.}
        \label{fig:dunce}
    \end{figure}

Take $F_1 = 1\ 3\ 6$ and $I_{F_1} = [\emptyset,\ 1\ 3\ 6]$. Next, $F_2 = 1\ 3\ 4$ and $F_3 = 3\ 4\ 8$ are both of \textbf{Case 2}, so $I_{F_2} = [4,\ 1\ 3\ 4]$ and $I_{F_3} = [8,\ 3\ 4\ 8]$. Moreover, $G_3 = \comp{1\ 3,\ 1\ 4,\ 1\ 6,\ 3\ 4,\ 3\ 6,\ 3\ 8,\ 4\ 8}$. Since $4\ 8 \in G_3$, we can take $F_4 = 4\ 6\ 8$. All its three vertices are matched, but not its edges $4\ 6,\ 6\ 8$. Therefore, $F_4$ is of \textbf{Case 3}. All four facets are shaded in the left subfigure of \cref{fig:dunce}. We will now decide $I_{F_4}$ according to the proof.

By construction, $W$ is the space generated by all cycles in $G_3$ and all $\partial F$ such that $F \notin \{F_1, F_2, F_3, F_4\}$.

Take $e = 6\ 8$ and the path $p_e = \comp{3\ 6,\ 3\ 8} \subseteq G_3$. Their union $z_e = p_e \cup \{e\}$ is a cycle in the $1$-skeleton $G$, highlighted by thick lines in the center subfigure of \cref{fig:dunce}. Observe that it is the boundary of the shaded area in the center subfigure, which consists of only unmatched triangles that are not $F_4$. Therefore, $z_e \in W$.

On the other hand, take $e' = 4\ 6$ and the path $p_{e'} = \comp{3\ 6,\ 3\ 4} \subseteq G_3$. Their union $z_{e'} = p_{e'} \cup \{e'\}$ is again a cycle in $G$, highlighted by thick lines in the right subfigure of \cref{fig:dunce}. It is the boundary of the shaded area in the right subfigure. In addition to the facets shaded in the center subfigure, this shaded area covers the unmatched facet $F_4$ and the matched $F_3$. In particular, $z_{e'}$ is a linear combination of $\partial F_4$, $\partial F_3$, and $z_e$. Since $\partial F_3, z_e \in W$ and $\partial F_4 \notin W$, it must be that $z_{e'} \notin W$.

We therefore take $I_{F_4} = [4\ 6,\ 4\ 6\ 8]$.
\end{example}

\begin{remark}
    The partitioning constructed in the proof of \cref{thm:2dpartitionability} is reminiscent of a shelling. In almost all cases we indeed construct a shelling step. However, it is well-known that shellability is much stronger than partitionability. The difference shows in {\bf Case 3} when both $ac, bc$ are unmatched. In this case, the intersection of $F_{i+1}$ with the existing complex is the edge $ab$ and vertex $c$, which is not valid for a shelling step.
\end{remark}

\section{AI disclosure and methodology}\label{sec:ai}
This paper is entirely human-written. All figures are human-made. All new constructions, proofs, and observations presented in the paper but not mentioned in this section are due to the author.

$B_{25,84}$ was essentially found by GPT-6 Pro (Chat Environment), and $B_{12, 31}^a$ and $B_{12, 31}^b$ were obtained by GPT-6.3 Astra Ultra (Work Environment). Their nonpartitionability was initially verified by GPT via integer programming. The combinatorial proofs of nonpartitionability presented here are due to the author. Among these, the proof of \cref{thm:b25nonpart} initially involved extensive case discussions and has been significantly shortened after the author used GPT-6.3 Astra Ultra for brainstorming.

The removal sequence for the non-evasiveness of $B_{12, 31}^a$ and $B_{12, 31}^b$ in \cref{rem:collapseevasive} was found by GPT-6.3 Astra Pro. 

The proof of \cref{thm:2dpartitionability} was found by GPT-6.3 Astra Ultra. 

The shelling of $\cS^k$ in \cref{sec:final} was developed with the assistance of GPT-6.3 Astra Pro. 

For transparency and as a reference for colleagues, the author’s prompting process is detailed below.
\begin{itemize}
    \item The author asked GPT to check the partitionability of the spheres constructed in \cite{bruno2026}, upon which GPT found a nonpartitionable relative complex arising from the sphere $S_{13}$. The author then asked GPT to construct a nonpartitionable Cohen--Macaulay manifold out of this complex. It returned a nonpartitionable ball $B$ constructed with the relative complex $Q$ from \cite{MR3519473} instead. 

    To the author's knowledge, $B$ is the first example of a nonpartitionable ball. It is similar to $B_{25, 84}$ but has trivial automorphism group. To simplify the process of proving nonpartitionability ``by hand," the author repeatedly experimented with GPT to find a more symmetric construction. This eventually led to $B_{25, 84}$.
    
    \item The author asked GPT to perform stellar moves on $B_{25, 84}$ to reduce the number of vertices, and to record the last nonpartitionable complex before a move turns it partitionable. This process yielded $B_{12, 31}^a$ and $B_{12, 31}^b$. The symmetries and decompositions of $B_{12, 31}^a$ and $B_{12, 31}^b$ were observed by the author.
    \item The author asked GPT to find a nonpartitionable $2$-dimensional Cohen--Macaulay complex with detailed instruction incorporating ideas inspired by \cite[Example 5]{MR2404561}. After several iterations, GPT claimed that such an example is impossible and volunteered the proof of \cref{thm:2dpartitionability} instead. 

    \item The author input the heuristics of finding a shelling of $\cS^k$ by inductively replacing (\ref{eq:oldfacets}) with (\ref{eq:newfacets}). Then, for the base case, the author asked GPT to search for a reversible shelling of $B_0^1$ using the symmetry $\tau$. The author also asked GPT to find a simple, symmetric replacement rule, which it succeeded after several iterations. The proof of the validity of the shelling is due to the author (GPT also gave a proof using computations on $h$-numbers, but the author ignored it).
\end{itemize}

The author accessed these models for free as a member of a colleague's ChatGPT for Academic Researchers workspace.

\section*{Acknowledgments}
The author is grateful to Bruno Benedetti for valuable insights and discussions, which led to Remarks \ref{rem:interior} and \ref{rem:collapseevasive}. The author thanks Dan Guyer and Isabella Novik for feedback that improved the clarity of the manuscript. The author also thanks Margaret Bayer, Aram Bingham, Kyle Celano, Rick Danner, Thiago Holleben, Marie Kramer, Jeremy Martin, and Shira Zerbib for discussions on the $2$-dimensional partitionability conjecture during the 2024 Graduate Research Workshop in Combinatorics. This research was supported by NSF MSPRF grant DMS-2602353. 

\bibliographystyle{amsalpha} 
\bibliography{ref}
\end{document}